\documentclass[letterpaper,reqno]{amsart}
\usepackage[textwidth=170mm,vmargin=1in,centering]{geometry}
\usepackage[T1]{fontenc}
\usepackage{amssymb}
\usepackage{cite}
\usepackage{enumerate}
\usepackage{bm}
\usepackage{esint}
\usepackage{graphicx,booktabs,placeins}
\usepackage{iftex}
\usepackage[hidelinks]{hyperref}
\hypersetup{
	pdftitle={Optimal-order error estimates for finite volume schemes for hyperbolic systems of conservation laws},
	pdfauthor={Aaron Brunk, Mária Lukáčová-Medviďová, Changsheng Yu}
}

\AtBeginDocument{\allowdisplaybreaks}

\numberwithin{equation}{section}

\theoremstyle{plain}
\newtheorem{thrm}{Theorem}[section]
\newtheorem{lmm}[thrm]{Lemma}
\newtheorem{crllr}[thrm]{Corollary}
\theoremstyle{definition}
\newtheorem{rmrk}[thrm]{Remark}
\newtheorem{Assumption}[thrm]{Assumption}

\newcommand{\ba}{\bm{a}}
\newcommand{\bb}{\bm{b}}
\newcommand{\be}{\bm{e}}
\newcommand{\bn}{\bm{n}}
\newcommand{\br}{\bm{r}}
\newcommand{\bu}{\bm{u}}
\newcommand{\bv}{\bm{v}}
\newcommand{\bw}{\bm{w}}
\newcommand{\bx}{\bm{x}}
\newcommand{\bz}{\bm{z}}

\newcommand{\bA}{\bm{A}}
\newcommand{\bD}{\bm{D}}
\newcommand{\bI}{\bm{I}}
\newcommand{\bR}{\bm{R}}
\newcommand{\bS}{\bm{S}}
\newcommand{\bff}{\mathbf{f}}

\newcommand{\DD}{\mathop{}\!\mathrm{D}}
\newcommand{\avs}[1]{\left\{\!\!\left\{ #1\right\}\!\!\right\}}
\newcommand{\jump}[1]{\left[\! \left[ #1 \right] \! \right]}

\newcommand{\softd}{\v{d}}

\ifpdf
  \NewCommandCopy{\amsEmail}{\email}
  \renewcommand{\email}[2][]{\amsEmail[#1]{\href{mailto:#2}{#2}}}
\fi

\title[Optimal-order error estimates for finite volume schemes]
  {Optimal-order error estimates for finite volume schemes for hyperbolic systems of conservation laws}

\author[A. Brunk]{Aaron Brunk}
\address[A. Brunk]{Institute of Mathematics, Johannes Gutenberg University Mainz,
  Staudingerweg 9, 55128 Mainz, Germany}
\email{abrunk@uni-mainz.de}

\author[M. Luk\'a\v{c}ov\'a-Medvi\v{d}ov\'a]{M\'aria Luk\'a\v{c}ov\'a-Medvi\v{d}ov\'a}
\address[M. Luk\'a\v{c}ov\'a-Medvi\v{d}ov\'a]{Institute of Mathematics, Johannes Gutenberg University Mainz,
  Staudingerweg 9, 55128 Mainz, Germany}
\address{RMU Co-Affiliate, Technical University Darmstadt, Germany}
\email{lukacova@uni-mainz.de}

\author[C. Yu]{Changsheng Yu}
\address[C. Yu]{Institute of Mathematics, Johannes Gutenberg University Mainz,
  Staudingerweg 9, 55128 Mainz, Germany}
\email{chayu@uni-mainz.de}

\thanks{A.B. and M. L.-M. acknowledge the support of the Gutenberg Research College and funding from the Mainz Institute of Multiscale Modeling (M3ODEL).
  This work was supported by the German Research Foundation (DFG, Deutsche Forschungsgemeinschaft) within the Priority Programme SPP 2256 under the project “Variational quantitative phase-field modelling and simulation of powder bed fusion additive manufacturing” (project number 441153493), and within the Priority Programme SPP 2410 “Hyperbolic Balance Laws: Complexity, Scales and Randomness” (project number 525800857). Further support was provided by the strategic Alliance Rhine-Main universities (RMU) through MULTIMIX}

\begin{document}

	\begin{abstract}
		We consider semi-discrete finite volume schemes for nonlinear hyperbolic systems of conservation laws. 
		The numerical flux consists of a central part and of a locally Lipschitz-continuous matrix-valued numerical viscosity.
		We prove the optimal first-order $L^2$ error estimate between a numerical and an exact regular solution on the life-span of the latter. 
	\end{abstract}
	
	\maketitle

	\section{Introduction}
	In this paper we prove the optimal convergence rate for entropy-stable finite volume schemes.
	We consider the general hyperbolic conservation law
	\begin{equation}\label{eq:intro-system}
		\partial_t\bu+\sum_{k=1}^d\partial_{x_k}\bff^k(\bu)=0,
		\qquad
		\bu(0,\bx)=\bu_0(\bx),
		\qquad
		(t,\bx)\in(0,T)\times\mathbb T^d,
	\end{equation}
	where $\bu$ is a solution, $\bff^k$ are the nonlinear fluxes, and $d$ denotes the spatial dimension, $d=1,2,3$.
	For simplicity of presentation, we apply periodic boundary conditions and denote the spatial domain by $\mathbb T^d$.

	We assume that the system \eqref{eq:intro-system} is endowed with a strictly
	convex entropy $\eta$ and associated entropy fluxes
	$q^1,\ldots,q^d$ satisfying
	\begin{equation*}
		\DD q^k(\bu)=\DD\eta(\bu)\DD\bff^k(\bu),
		\qquad k=1,\ldots,d,
		\qquad
		\DD^2\eta(\bu)>0\quad\text{in }\mathcal G,
	\end{equation*}
	where $\mathcal G\subset\mathbb R^m$ is an open convex set
	of admissible states.
	Consequently, smooth solutions satisfy the corresponding entropy
	conservation law, while admissible weak solutions are supposed
	to fulfil the entropy inequality
	\begin{equation*}
		\partial_t\eta(\bu)
		+\sum_{k=1}^d\partial_{x_k}q^k(\bu)\leq0
	\end{equation*}
	in the weak sense.
	
	Although a consistent first-order finite volume
	approximation of a smooth solution to \eqref{eq:intro-system} is
	formally expected to converge at order one, proving this rate for
	systems is delicate: nonlinear stability has to be combined with
	consistency without losing an order when cell interface jumps are
	estimated.  
	
	The entropy $\eta$ provides the relative entropy
	\[
	\eta(\bv\mid\bu)
	:=\eta(\bv)-\eta(\bu)-\DD\eta(\bu)\cdot(\bv-\bu),
	\]
	and thereby a natural metric for comparing two solutions $\bu$ and $\bv$. 
	Originating in weak--strong stability, this technique has
	developed into a common tool for the convergence analysis of
	entropy-stable approximations, both in a priori and residual-based a posteriori
	estimates; see, for example,
	\cite{FeireislEtAl2021,dedner2025posteriori}. 
	
	For nonlinear hyperbolic balance laws, Jovanovi\'c and Rohde
	\cite{jovanovic2006error} established a general fully discrete
	relative-entropy estimate on quasi-uniform meshes.  Under uniform
	boundedness of the numerical states and a cell entropy
	inequality, they proved the error estimate
	\begin{equation}\label{eq:intro-jovanovic-rate}
		\|\bu_h-\bu^{\mathrm{ex}}\|_{L^2((0,T)\times \mathbb T^d)}
		\leq C(h+\Delta t)^{1/2}.
	\end{equation}
	Jovanovi\'c later
	verified this framework for the fully discrete Lax--Friedrichs method
	on one-dimensional nonuniform meshes, including balance laws with
	source terms~\cite{jovanovic2008lax}.  These works cover a broad class
	of equations and numerical schemes.  Their dissipation controls the
	total jumps of the numerical solution; pairing these jumps with the
	variation of the strong solution leads to the square-root rate in
	\eqref{eq:intro-jovanovic-rate}.  The recent study
	\cite{lukacova2024challenges} presents this relative-entropy approach
	as a general framework for finite volume schemes and identifies the expected first-order rate
	for smooth solutions as an open issue at this level of generality.
	
	An important step is to convert entropy dissipation into
	weak-BV control and then estimate the error through consistency
	residuals.  Canc\`es, Mathis, and Seguin~\cite{cances2016error} used
	this strategy for time-explicit finite volume approximations on general
	unstructured meshes, covering invariant-domain and entropy-stable
	fluxes such as the Rusanov flux.  They obtained a space--time
	$L^2$ error of order $h^{1/4}$.  For the Godunov method based on the
	exact Riemann solver, Luk\'a\v{c}ov\'a and Yuan
	\cite{lukavcova2023convergence} proved entropy stability, weak-BV
	estimates, and consistency for the complete Euler system, leading to
	convergence towards a dissipative measure-valued solution and strong convergence 
	to a strong solution on its lifespan.  The subsequent
	relative-energy analysis~\cite{lukavcova2022error} establishes
	\begin{equation*}
		\sup_{0\leq t\leq T}
		\|\bu_h(t)-\bu^{\mathrm{ex}}(t)\|_{L^2(\mathbb T^d)}\leq C h^{1/4}.
	\end{equation*}
	Under an additional uniform total-variation bound, this convergence rate
	improves to $h^{1/2}$.  The strength of these approaches lies
	in their robustness with respect to the flux, mesh geometry, or the
	physical complexity of the Euler system.  At the error-estimate stage,
	the method enters primarily through weak-BV and consistency bounds;
	the details of a particular numerical flux are therefore no
	longer retained, and the resulting rates reflect the available size of
	these residuals.  This breadth is important when comparing rates: on
	general multi-dimensional unstructured meshes, geometric effects may
	already prevent a first-order estimate even for linear transport
	\cite{cances2016error}.
	
	Several sharper results show how further analytical or discretization
	structure can avoid this loss.  For one-dimensional upwind
	finite volume methods on nonuniform meshes, Bouche, Ghidaglia, and
	Pascal~\cite{bouche2011optimal} obtained the optimal first-order rate
	by introducing a geometric corrector in each characteristic field;
	their construction uses a smooth characteristic decomposition 
	and a specific condition on the characteristic speeds of the strong solution.  For fully discrete
	Runge--Kutta discontinuous Galerkin methods of degree $k\geq1$, Zhang
	and Shu~\cite{zhang2006error} proved the general estimate
	$O(h^{k+1/2}+\Delta t^2)$ and recovered the optimal spatial order
	$h^{k+1}$ for suitably structured upwind fluxes.  Recent analyses of
	high-order entropy-stable SBP discretizations reinforce the same theme.  
	Ranocha~\cite{ranocha2026convergence} uses
	Tadmor's entropy conservation identity in a discrete relative entropy argument
	to obtain an $O(h^p)$ bound on the discrete $L^2$ error for
	entropy-conservative flux-differencing schemes based on SBP operators
	of order $p>d/2$.
	Worku, Del Rey Fern\'andez, and Zingg~\cite{worku2026convergence}
	prove convergence of entropy-stable continuous SBP schemes
	for symmetric hyperbolic systems under the
	order condition $p>1+d/2$.
	Together, these developments indicate that relative
	entropy and related entropy-energy arguments are becoming a promising
	unifying mechanism, while the attainable rate depends on
	how much of the residual remains in the error equation.
	
	In the present work, we prove optimal first-order $L^2$ error
	estimates for general semi-discrete finite volume schemes. 
	The numerical fluxes have the form
	\begin{equation*}
		\widehat{\bff}^{\,k}(\ba,\bb)
		=\frac{\bff^k(\ba)+\bff^k(\bb)}2
		-\bD^k(\ba,\bb)(\bb-\ba),
		\qquad k=1,\ldots,d,
	\end{equation*}
	where matrix-valued viscosity $\bD^k$ is locally Lipschitz-continuous with respect to the two interface states,
	and yields an entropy-stable finite volume scheme satisfying Tadmor's criterion~\cite[(3.10)]{tadmor2003entropy}.
	
	\par\medskip
	\noindent\fbox{%
		\begin{minipage}{\dimexpr\linewidth-2\fboxsep-2\fboxrule\relax}
			The main contributions of this paper can be summarized as follows:
			\begin{enumerate}[(i)]
				\item In one spatial dimension, we prove the optimal-order error
				estimate
				\begin{equation*}
					\sup_{0\leq t\leq T}
					\|\bu_h(t)-\bu^{\mathrm{ex}}(t)\|_{L^2(\mathbb T)}\leq Ch,
				\end{equation*}
				for the entropy-stable semi-discrete finite volume schemes
				on the lifespan of an exact regular solution.
				
				\item For multi-dimensional problems, we extend the optimal-order error 
				estimates under the additional assumption that the numerical solutions remain
				bounded independently of $h$.
				
				\item We obtain an $O(h^{1/2})$ error
				estimate for the discrete gradient in the space--time $L^2$ norm
				under an additional coercivity condition on the total
				numerical entropy dissipation.
				
				\item The results apply to the multi-dimensional compressible 
				Euler equations, yielding an optimal-order estimate for the so-called relative energy.
			\end{enumerate}
		\end{minipage}%
	}
	\par\medskip

	The paper is organized as follows.
	Section~\ref{sec:one-dimensional-model} introduces the
	one-dimensional hyperbolic conservation law, its strong solution, and the
	relative entropy framework.  Section~\ref{sec:scheme} presents the finite volume method and its
	entropy stability properties.
	Section~\ref{sec:optimal-error} derives the relative-entropy estimate
	and proves the optimal first-order error estimate in one space dimension.
	The extension to periodic Cartesian meshes in several space
	dimensions is given in Section~\ref{sec:multidimensional}, and
	Section~\ref{sec:euler-application} applies the general result to the
	multi-dimensional complete Euler system.
	Section~\ref{sec:numerical-test} presents numerical tests for the
	two-dimensional Euler system.

	\section{One-dimensional model}
	\label{sec:one-dimensional-model}
	
	Let $\bu
	=(u^1,\ldots,u^m)^{\mathsf T}$ denote the vector of conserved
	variables and let $\bff=(f^1,\ldots,f^m)^{\mathsf T}$ be the associated
	flux function.  We consider the periodic Cauchy problem
	\begin{equation}\label{eq:system}
		\partial_t \bu+\partial_x \bff(\bu)=0,
		\qquad
		\bu(0,x)=\bu_0(x),
		\qquad
		(t,x)\in(0,T)\times\mathbb T.
	\end{equation}
	For simplicity of presentation, we consider periodic boundary conditions, 
	but the results presented here can be generalised to other boundary conditions, e.g. no-slip.
	Let $\mathbb T$ be the one-dimensional torus and
	$\bu:[0,T]\times\mathbb T\to\mathcal G\subset\mathbb R^m$.  The open
	convex set $\mathcal G$ is the set of physically admissible states, and
	\[
	\bff\in C^4(\mathcal G;\mathbb R^m),
	\qquad
	\bu_0:\mathbb T\to\mathcal G.
	\]
	With the notation
	\[
	\bA(\bu):=\DD\bff(\bu),
	\]
	the quasilinear form of \eqref{eq:system} is
	\begin{equation*}
		\partial_t\bu+\bA(\bu)\partial_x\bu=0.
	\end{equation*}
	Hyperbolicity means that $\bA(\bu)$ is diagonalizable over $\mathbb R$
	with real eigenvalues, which are the characteristic speeds of the
	system.  
	Assume that the system admits a strictly convex
	entropy--entropy flux pair
	$(\eta,q)\in C^4(\mathcal G)\times C^4(\mathcal G)$ satisfying
	\begin{equation*}
		\DD q(\bu)=\DD\eta(\bu)\DD\bff(\bu),
		\qquad
		\DD^2\eta(\bu)>0.
	\end{equation*}
	Differentiating the first identity shows that
	\begin{equation*}
		\bS(\bu):=\DD^2\eta(\bu),
		\qquad
		\bS(\bu)\bA(\bu)
		=\bigl(\bS(\bu)\bA(\bu)\bigr)^{\mathsf T}.
	\end{equation*}
	
	Every regular solution satisfies the entropy conservation law
	\begin{equation*}
		\partial_t\eta(\bu)+\partial_xq(\bu)=0.
	\end{equation*}
	Periodicity therefore implies the conservation identities
	\begin{equation*}
		\frac{\mathrm d}{\mathrm dt}\int_{\mathbb T}\bu(t,x)\,\mathrm dx=0,
		\qquad
		\frac{\mathrm d}{\mathrm dt}\int_{\mathbb T}\eta(\bu(t,x))\,\mathrm dx=0.
	\end{equation*}
	These identities hold as long as the solution remains regular.  Since
	nonlinear hyperbolic systems may develop shocks from smooth initial data,
	all estimates below are understood on a fixed interval $[0,T]$ contained
	in the lifespan of the strong solution.
	
	\subsection{Local strong solutions}
	
	In what follows, we recall the standard well-posedness result for 
	hyperbolic conservation laws; see Majda
	\cite[Chapter~2]{Majda1984}.
	
	\begin{thrm}[\textbf{Local well-posedness of strong solutions}]
		\label{thm:local-strong-solution}
		For the Cauchy problem \eqref{eq:system},
		assume that $\bff$ and $\eta$ are
		sufficiently smooth, and let
		$\bu_0\in H^s(\mathbb T;\mathbb R^m), s\geq2$.  Assume that the range of
		$\bu_0$ is compactly contained in $\mathcal G$.  Then there exist
		$T_*>0$ and a unique strong solution of
		\eqref{eq:system} such that
		\begin{equation*}
			\bu\in C\bigl([0,T_*];H^s(\mathbb T;\mathbb R^m)\bigr)
			\cap C^1\bigl([0,T_*];H^{s-1}(\mathbb T;\mathbb R^m)\bigr),
			\qquad
			\bu(0)=\bu_0,
		\end{equation*}
		and its range is contained in a compact subset of $\mathcal G$.
		The solution depends continuously on the initial data in $H^s$.
	\end{thrm}
	
	If $s\geq4$, the one-dimensional Sobolev embedding and
	\eqref{eq:system} imply, on every closed time interval contained in the
	lifespan of the strong solution,
	\begin{equation*}
		\bu\in W^{1,\infty}
		\bigl(0,T;W^{2,\infty}(\mathbb T;\mathbb R^m)\bigr)
		\cap L^\infty
		\bigl(0,T;W^{3,\infty}(\mathbb T;\mathbb R^m)\bigr).
	\end{equation*}
	
	\subsection{Relative entropy inequality}
	
	Let us define the relative entropy
	\begin{equation*}
		\eta(\ba\mid\bb)
		:=\eta(\ba)-\eta(\bb)-\DD\eta(\bb)\cdot(\ba-\bb).
	\end{equation*}
	On every compact convex set $\mathcal{K}\Subset\mathcal G$, uniformly strict convexity
	ensures the existence of constants $0<c_\eta\leq C_\eta$ such that
	\begin{equation}\label{eq:entropy-equivalence}
		c_\eta|\ba-\bb|^2
		\leq\eta(\ba\mid\bb)
		\leq C_\eta|\ba-\bb|^2,
		\qquad \ba,\bb\in\mathcal{K}.
	\end{equation}
	
	Let $\bv$ be an entropy solution of \eqref{eq:system}, in the sense that,
	for every $\boldsymbol\varphi\in
	C_c^\infty((0,T)\times\mathbb T;\mathbb R^m)$ and every nonnegative
	$\varphi\in C_c^\infty((0,T)\times\mathbb T)$, we have
	\begin{align*}
		\int_0^T\int_{\mathbb T}
		\bigl[\bv\cdot\partial_t\boldsymbol\varphi
		+\bff(\bv)\cdot\partial_x\boldsymbol\varphi\bigr]
		\,\mathrm dx\,\mathrm dt&=0,
		\qquad
		\bv,\bff(\bv)\in L^1(0,T;L^1(\mathbb T;\mathbb R^m)),
		\\
		\int_0^T\int_{\mathbb T}
		\bigl[\eta(\bv)\partial_t\varphi
		+q(\bv)\partial_x\varphi\bigr]
		\,\mathrm dx\,\mathrm dt&\geq0,
		\qquad
		\eta(\bv),q(\bv)\in L^1(0,T;L^1(\mathbb T)).
	\end{align*}
	Let $\bu$ be a strong solution of the same system.  Suppose that
	the ranges of $\bv$ and $\bu$ are contained in a compact convex set
	$\mathcal{K}\Subset\mathcal G$.  Define the relative entropy flux by
	\begin{equation*}
		q(\bv\mid\bu)
		:=q(\bv)-q(\bu)
		-\DD\eta(\bu)\cdot\bigl(\bff(\bv)-\bff(\bu)\bigr).
	\end{equation*}
	Then, for every such nonnegative test function $\varphi$, the relative
	entropy satisfies
	\begin{align*}
		&\int_0^T\int_{\mathbb T}
		\bigl[\eta(\bv\mid\bu)\partial_t\varphi
		+q(\bv\mid\bu)\partial_x\varphi\bigr]
		\,\mathrm dx\,\mathrm dt
		\\
		&\qquad\geq
		\int_0^T\int_{\mathbb T}
		\varphi\,\partial_x\bu\cdot\DD^2\eta(\bu)
		\bigl[
		\bff(\bv)-\bff(\bu)
		-\DD\bff(\bu)(\bv-\bu)
		\bigr]
		\,\mathrm dx\,\mathrm dt.
	\end{align*}
	See
	\cite[Section~5.2]{dafermos2016hyperbolic} for details.

	\section{Finite volume schemes}
	\label{sec:scheme}
	
	\subsection{One-dimensional mesh and discrete space}
	We start by introducing the one-dimensional finite volume method.
	Let $N\in\mathbb N$, set $h=N^{-1}$, and introduce the periodic index set
	$\mathbb Z_N:=\{0,\ldots,N-1\}$.
	The computational domain is divided into a finite number of mesh cells.
	The cell interfaces and mesh cells are denoted by
	\[
	x_{j+\frac12}:=\left(j+\frac12\right)h,
	\qquad
	I_j:=\bigl(x_{j-\frac12},x_{j+\frac12}\bigr),
	\qquad j\in\mathbb Z_N.
	\]
	The computational mesh is denoted by 
	\[
	\mathcal T_h:=\{I_j:j\in\mathbb Z_N\}, 
	\]
	and the common interface of $I_j$ and $I_{j+1}$ by
	\[
	\sigma_{j+\frac12}:=\{x_{j+\frac12}\}=I_j|I_{j+1}.
	\]
	
	Following the standard finite volume notation, we define the scalar
	piecewise constant space
	\[
	Q_h:=\left\{w_h\in L^1(\mathbb T):
	w_h|_{I_j}=w_j\in\mathbb R\ \text{for every }I_j\in\mathcal T_h\right\},
	\]
	and use $[Q_h]^m$ for vector-valued functions.  The cell-average
	projection $\Pi_h:L^1(\mathbb T;\mathbb R^m)\to[Q_h]^m$ is defined by
	\begin{equation*}
		(\Pi_h\bw)|_{I_j}=\bw_j
		:=\frac1h\int_{I_j}\bw(x)\,\mathrm dx.
	\end{equation*}
	The semi-discrete numerical solution is reconstructed as
	\begin{equation*}
		\bu_h(t,x)=\bu_{h,j}(t),
		\qquad x\in I_j,
	\end{equation*}
	so that $\bu_h(t,\cdot)\in[Q_h]^m$.
	
	For a vector grid function $\bw_h\in[Q_h]^m$, its inner and outer traces
	at $\sigma_{j+\frac12}=I_j|I_{j+1}$ are $\bw_j$ and $\bw_{j+1}$.
	Accordingly, we use the following notation for averages and jumps.
	\begin{equation*}
		\avs{\bw}_{j+\frac12}:=\frac{\bw_j+\bw_{j+1}}2,
		\qquad
		\jump{\bw}_{j+\frac12}:=\bw_{j+1}-\bw_j.
	\end{equation*}
	
	\subsection{Numerical flux}
	
	For prescribed initial cell values $\bu_h^0\in[Q_h]^m$ and a two-point
	numerical flux $\widehat{\bff}$, the semi-discrete finite volume scheme reads
	\begin{equation}\label{eq:fv}
		\begin{aligned}
			\frac{\mathrm d\bu_{h,j}}{\mathrm dt}
			&+\frac{\widehat{\bff}(\bu_{h,j},\bu_{h,j+1})
				-\widehat{\bff}(\bu_{h,j-1},\bu_{h,j})}{h}=0,
			&&j\in\mathbb Z_N,\\
			\bu_{h,j}(0)&=\bu_{h,j}^0.
		\end{aligned}
	\end{equation}
	Here the initial data are prescribed as follows.
	\begin{equation}\label{eq:cell-average-initialization}
		\bu_h^0:=\Pi_h\bu_0,
		\qquad
		\bu_{h,j}(0)=\bu_{h,j}^0
		=\frac1h\int_{I_j}\bu_0(x)\,\mathrm dx.
	\end{equation}	
	The numerical flux considered in this work is
	given by a central flux plus a numerical viscosity term
	\begin{equation}\label{eq:matrix-flux}
		\widehat{\bff}(\ba,\bb)
		:=\frac{\bff(\ba)+\bff(\bb)}2
		-\bD(\ba,\bb)(\bb-\ba),
	\end{equation}
	where the numerical viscosity matrix 
	\begin{equation}\label{eq:matrix-viscosity-regularity}
		\bD\in C^{0,1}_{\mathrm{loc}}
		(\mathcal G\times\mathcal G;\mathbb R^{m\times m})
	\end{equation}
	does not depend on $h$.  The matrix $\bD$ depends on space and time only
	through the two states supplied to the numerical flux.
	
	\begin{rmrk}[\textbf{Examples of numerical fluxes}]
		\label{rem:examples-of-matrix-fluxes}
		The following standard fluxes belong to the class of fluxes in 
		\eqref{eq:matrix-flux} and \eqref{eq:matrix-viscosity-regularity}.
		\begin{enumerate}
			\item \emph{Lax--Friedrichs flux}~\cite{toro2009riemann}.  For a constant
			$a_{\mathrm{LF}}>0$,
			\begin{align*}
				\widehat{\bff}(\ba,\bb)
				=\frac{\bff(\ba)+\bff(\bb)}2
				-\bD(\bb-\ba),
				\qquad
				\bD=\frac{a_{\mathrm{LF}}}{2}\bI.
			\end{align*}
			
			\item \emph{Local Lax--Friedrichs (Rusanov) flux}~\cite{toro2009riemann}.  Let
			$a_{\mathrm{Rus}}(\ba,\bb)$ be locally Lipschitz-continuous and satisfy
			\[
			a_{\mathrm{Rus}}(\ba,\bb)
			\geq
			\max_{0\leq\theta\leq1}
			\rho \left(
			\bA\bigl((1-\theta)\ba+\theta\bb\bigr)
			\right),
			\]
			where $\rho$ denotes the spectral radius.
			Then the numerical flux is given by
			\begin{align*}
				\widehat{\bff}(\ba,\bb)
				=\frac{\bff(\ba)+\bff(\bb)}2
				-\bD(\ba,\bb)(\bb-\ba),
				\qquad
				\bD(\ba,\bb)
				=\frac{a_{\mathrm{Rus}}(\ba,\bb)}2\bI.
			\end{align*}
			
			\item \emph{Osher flux}~\cite{dumbser2011universal,osher1982upwind}.
			The numerical flux is given by
			\begin{equation*}
				\widehat{\bff}(\ba,\bb)
				=\frac{\bff(\ba)+\bff(\bb)}2
				-\frac12\int_0^1
				\left|\bA\bigl(\boldsymbol\phi(\theta;\ba,\bb)\bigr)\right|
				\partial_\theta\boldsymbol\phi(\theta;\ba,\bb)
				\,\mathrm d\theta.
			\end{equation*}
			Here $\boldsymbol\phi(\cdot;\ba,\bb):[0,1]\to\mathcal G$
			is a piecewise $C^1$ path satisfying
			$\boldsymbol\phi(0;\ba,\bb)=\ba$ and
			$\boldsymbol\phi(1;\ba,\bb)=\bb$, and
			$|\bA|:=\bR|\boldsymbol\Lambda|\bR^{-1}$ for
			$\bA=\bR\boldsymbol\Lambda\bR^{-1}$.
			If we assume that
			\[
			\partial_\theta\boldsymbol\phi(\theta;\ba,\bb)
			=\boldsymbol B_\phi(\theta;\ba,\bb)(\bb-\ba),
			\]
			where $\boldsymbol B_\phi$ is locally Lipschitz-continuous in
			$(\ba,\bb)$, then the flux can be rewritten as
			\begin{align*}
				\widehat{\bff}(\ba,\bb)
				&=\frac{\bff(\ba)+\bff(\bb)}2
				-\bD(\ba,\bb)(\bb-\ba),\\
				\bD(\ba,\bb)
				&=\frac12\int_0^1
				\left|\bA\bigl(\boldsymbol\phi(\theta;\ba,\bb)\bigr)\right|
				\boldsymbol B_\phi(\theta;\ba,\bb)
				\,\mathrm d\theta.
			\end{align*}
			For example, the straight path
			$\boldsymbol\phi(\theta;\ba,\bb)=(1-\theta)\ba+\theta\bb$
			corresponds to $\boldsymbol B_\phi=\bI$.
			
			\item \emph{Roe flux}~\cite{roe1981approximate}.  Consider a 
			locally Lipschitz-continuous Roe matrix
			$\overline{\bA}(\ba,\bb)
			=\bR\boldsymbol\Lambda\bR^{-1}$ satisfying
			\[
			\overline{\bA}(\ba,\bb)(\bb-\ba)
			=\bff(\bb)-\bff(\ba).
			\]
			The corresponding flux and numerical viscosity matrix are
			\begin{align*}
				\widehat{\bff}(\ba,\bb)
				=\frac{\bff(\ba)+\bff(\bb)}2
				-\bD(\ba,\bb)(\bb-\ba),
				\qquad
				\bD(\ba,\bb)
				=\frac12
				\left|\overline{\bA}(\ba,\bb)\right|,
			\end{align*}
			where
			$\left|\overline{\bA}\right|
			:=\bR|\boldsymbol\Lambda|\bR^{-1}$.
			
			\item \emph{HLL flux}~\cite{harten1983upstream}.  Let
			$s_L(\ba,\bb)<s_R(\ba,\bb)$ be locally Lipschitz-continuous bounds on the
			left and right wave speeds, abbreviated below as $s_L$ and $s_R$.
			The HLL flux reads
			\[
			\widehat{\bff}(\ba,\bb)
			=
			\begin{cases}
				\bff(\ba), & 0\leq s_L,\\[1mm]
				\dfrac{s_R\bff(\ba)-s_L\bff(\bb)
					+s_Ls_R(\bb-\ba)}{s_R-s_L},
				& s_L<0<s_R,\\[3mm]
				\bff(\bb), & s_R\leq0.
			\end{cases}
			\]
			Equivalently, its numerical viscosity can be written as
			\begin{align*}
				\bD(\ba,\bb)(\bb-\ba)
				={}\frac12\left\{
				a_0(\bb-\ba)
				+a_1\bigl[\bff(\bb)-\bff(\ba)\bigr]\right\},\quad
				a_0=\frac{|s_L|s_R-|s_R|s_L}{s_R-s_L},\quad
				a_1=\frac{|s_R|-|s_L|}{s_R-s_L}.
			\end{align*}
			Since
			\[
			\bff(\bb)-\bff(\ba)
			=\left[\int_0^1
			\bA\bigl((1-\theta)\ba+\theta\bb\bigr)
			\,\mathrm d\theta\right](\bb-\ba),
			\]
			one may take
			\[
			\bD(\ba,\bb)
			=\frac12\left[
			a_0\bI+a_1\int_0^1
			\bA\bigl((1-\theta)\ba+\theta\bb\bigr)
			\,\mathrm d\theta\right].
			\]
			In particular, \(\bD\) is a locally Lipschitz-continuous function if
			\(s_R-s_L\) is bounded away from zero.
		\end{enumerate}
	\end{rmrk}

	\subsection{Projected strong solution}
	We assume that a strong solution $\bu^{\mathrm{ex}}$ of \eqref{eq:system}
	exists 
	on $[0,T]$, with $0<T<T_*$, taking values in a compact convex set
	$\mathcal{K}^{\mathrm{ex}}\Subset\mathcal G$ and satisfying
	\begin{equation*}
		\bu^{\mathrm{ex}}\in W^{1,\infty}
		\bigl(0,T;W^{2,\infty}(\mathbb T;\mathbb R^m)\bigr)
		\cap L^\infty
		\bigl(0,T;W^{3,\infty}(\mathbb T;\mathbb R^m)\bigr).
	\end{equation*}
	Define its cell-average projection by
	\begin{equation}\label{eq:projection}
		\bu^{\mathrm{ex}}_j(t)
		:=(\Pi_h\bu^{\mathrm{ex}}(t))|_{I_j}
		=\frac1h\int_{I_j}\bu^{\mathrm{ex}}(t,x)\,\mathrm dx.
	\end{equation}
	By convexity of $\mathcal{K}^{\mathrm{ex}}$,
	\begin{equation}\label{eq:projected-exact-range}
		\bu^{\mathrm{ex}}_j(t)\in\mathcal{K}^{\mathrm{ex}},
		\qquad j\in\mathbb Z_N,\quad 0\leq t\leq T.
	\end{equation}
	
	\begin{lmm}[\textbf{Pointwise truncation error}]\label{lem:truncation}
		Let $\bu_0\in H^s(\mathbb T;\mathbb R^m)$ for an integer $s\geq4$, and
		let $\bu^{\mathrm{ex}}$ be the corresponding strong solution of
		\eqref{eq:system} supplied by Theorem~\ref{thm:local-strong-solution}.
		Let $0<T<T_*$ lie in its lifespan.  Then
		\begin{equation}\label{eq:projected-equation}
			\frac{\mathrm d\bu^{\mathrm{ex}}_j}{\mathrm dt}
			+\frac{\widehat{\bff}(\bu^{\mathrm{ex}}_j,\bu^{\mathrm{ex}}_{j+1})
				-\widehat{\bff}(\bu^{\mathrm{ex}}_{j-1},\bu^{\mathrm{ex}}_j)}{h}
			=\br_j,
		\end{equation}
		where
		\begin{equation}\label{eq:truncation-bound}
			\max_{0\leq t\leq T}\max_j|\br_j(t)|\leq Ch.
		\end{equation}
		The constant may depend on the supremum and Lipschitz bounds of $\bD$
		on $\mathcal{K}^{\mathrm{ex}}\times\mathcal{K}^{\mathrm{ex}}$.
	\end{lmm}
	
	\noindent The proof of Lemma~\ref{lem:truncation} is given in
	Appendix~\ref{app:truncation-error}.  The pointwise estimate \eqref{eq:truncation-bound}
	immediately implies
	\begin{equation}\label{eq:truncation-discrete-l2}
		h\sum_{j\in\mathbb Z_N}|\br_j(t)|^2\leq Ch^2,
		\qquad 0\leq t\leq T.
	\end{equation}
	
	\subsection{Entropy stability}
	\label{sec:scheme-entropy-stability}
	
	Let us define the entropy potential
	\begin{equation*}
		\psi(\ba):=\DD\eta(\ba)\cdot\bff(\ba)-q(\ba).
	\end{equation*}
	For the numerical flux \eqref{eq:matrix-flux}, the quantity
	\begin{equation}\label{eq:numerical-entropy-production}
		\mathcal P(\ba,\bb)
		:=\psi(\bb)-\psi(\ba)
		-\bigl(\DD\eta(\bb)-\DD\eta(\ba)\bigr)
		\cdot\widehat{\bff}(\ba,\bb)
	\end{equation}
	is called the \emph{numerical entropy dissipation}.  It decomposes into
	central and viscous parts as
	\begin{equation}\label{eq:production-decomposition}
		\mathcal P(\ba,\bb)
		=\mathcal P^{\mathrm c}(\ba,\bb)
		+\mathcal P^{\mathrm v}(\ba,\bb),
	\end{equation}
	where
	\begin{align*}
		\mathcal P^{\mathrm c}(\ba,\bb)
		&:={}
		\psi(\bb)-\psi(\ba)
		-\frac12\bigl(\DD\eta(\bb)-\DD\eta(\ba)\bigr)
		\cdot\bigl(\bff(\ba)+\bff(\bb)\bigr),
		\\
		\mathcal P^{\mathrm v}(\ba,\bb)
		&:={}
		\bigl(\DD\eta(\bb)-\DD\eta(\ba)\bigr)
		\cdot\bD(\ba,\bb)(\bb-\ba).
	\end{align*}
	
	\begin{Assumption}[\textbf{Entropy stability}]
		\label{ass:entropy-stability}
		Let $\mathcal{K}\Subset\mathcal G$ be compact and convex.  The
		numerical flux is assumed to satisfy
		\begin{equation*}
			\mathcal P(\ba,\bb)\geq0,
			\qquad \ba,\bb\in\mathcal{K}.
		\end{equation*}
	\end{Assumption}

	We also record the exact entropy balance.
	Let us define the numerical entropy flux
	\begin{equation*}
		\widehat q(\ba,\bb)
		:=\frac12\bigl(\DD\eta(\ba)+\DD\eta(\bb)\bigr)
		\cdot\widehat{\bff}(\ba,\bb)
		-\frac12\bigl(\psi(\ba)+\psi(\bb)\bigr).
	\end{equation*}
	Then the numerical solution of \eqref{eq:fv} satisfies the exact cellwise entropy
	balance
	\begin{align*}
		\frac{\mathrm d}{\mathrm dt}\eta(\bu_{h,j})
		+\frac{\widehat q(\bu_{h,j},\bu_{h,j+1})
			-\widehat q(\bu_{h,j-1},\bu_{h,j})}{h}
		=-\frac{1}{2h}\left[
		\mathcal P(\bu_{h,j-1},\bu_{h,j})
		+\mathcal P(\bu_{h,j},\bu_{h,j+1})
		\right].
	\end{align*}
	Consequently, under periodic boundary conditions, we have
	\begin{equation*}
		\frac{\mathrm d}{\mathrm dt}
		\left[h\sum_j\eta(\bu_{h,j})\right]
		+\sum_j\mathcal P(\bu_{h,j},\bu_{h,j+1})=0.
	\end{equation*}
	
	\begin{rmrk}[\textbf{Entropy stability of the numerical flux examples}]
		Let us shortly discuss
		the entropy stability of the examples reported in
		Remark~\ref{rem:examples-of-matrix-fluxes}.
		\begin{enumerate}[(i)]
			\item \emph{Lax--Friedrichs and Rusanov fluxes.}
			These fluxes are entropy-stable provided their
			respective viscosity coefficients $a_{\mathrm{LF}}$ and
			$a_{\mathrm{Rus}}(\ba,\bb)$ are chosen sufficiently large;
			see Tadmor~\cite{tadmor2003entropy}.
			
			\item \emph{Osher flux.}
			The Osher flux
			is entropy-stable provided $\boldsymbol\phi$ is the ordered
			rarefaction path described by Luk\'a\v{c}ov\'a and
			Tadmor~\cite{lukacova2009entropy}.
			Such paths exist for two sufficiently close interface states.
			
			\item \emph{Roe flux.}
			The classical Roe flux does not guarantee entropy stability.
			Entropy corrections to ensure entropy stability of the Roe flux can be found
			in the literature; see, e.g., Tadmor~\cite{tadmor2003entropy}.
			
			\item \emph{HLL flux.}
			The HLL flux is entropy-stable provided
			\begin{equation*}
				s_L(\ba,\bb)<s_R(\ba,\bb),\qquad
				s_L(\ba,\bb)\leq s_L^{\mathrm{ex}}(\ba,\bb),
				\qquad
				s_R(\ba,\bb)\geq s_R^{\mathrm{ex}}(\ba,\bb),
				\qquad \ba,\bb\in\mathcal{K},
			\end{equation*}
			where $s_L^{\mathrm{ex}}(\ba,\bb)$ and $s_R^{\mathrm{ex}}(\ba,\bb)$
			denote, respectively, the left and right wave speeds of an
			entropy-admissible exact Riemann solution 
			with left state $\ba$ and right state $\bb$;
			see Chen and Shu~\cite{chen2017entropy}.
		\end{enumerate}
	\end{rmrk}

	\section{Optimal-order error estimate}
	\label{sec:optimal-error}
	
	In this section, we establish the main optimal-order error estimate.
	The proof is divided into two stages.  In
	Section~\ref{sec:relative-entropy-stability}, we first establish a relative
	entropy estimate with the assumption that the numerical states remain
	in a compact set.  In
	Section~\ref{sec:optimal-estimate-bootstrap}, we then use this conditional
	estimate in a bootstrap argument to prove that the numerical solution cannot leave
	that compact set before time $T$.
	Section~\ref{sec:coercive-error-estimates} derives an additional
	discrete gradient error estimate under the coercivity assumption on
	the total numerical entropy dissipation.
	
	\subsection{Error estimates in relative entropy}
	\label{sec:relative-entropy-stability}
	
	Let $\bu^{\mathrm{ex}}$ be the strong solution of \eqref{eq:system}
	on $[0,T]$, satisfying
	\begin{equation*}
		\bu^{\mathrm{ex}}\in W^{1,\infty}
		\bigl(0,T;W^{2,\infty}(\mathbb T;\mathbb R^m)\bigr)
		\cap L^\infty
		\bigl(0,T;W^{3,\infty}(\mathbb T;\mathbb R^m)\bigr).
	\end{equation*}
	We denote the numerical error on the cell $I_j$ by
	\begin{equation*}
		\be_j(t):=\bu_{h,j}(t)-\bu^{\mathrm{ex}}_j(t),
	\end{equation*}
	where $\bu_{h,j}$ is the numerical solution of \eqref{eq:fv} and
	$\bu^{\mathrm{ex}}_j$ is the cell average of the exact solution
	defined in \eqref{eq:projection}.
	
	\begin{thrm}[\textbf{Error estimates in relative entropy}]
		\label{thm:relative-entropy}
		Let $\bu_0\in H^s(\mathbb T;\mathbb R^m)$ for an integer $s\geq4$, and
		let $\bu^{\mathrm{ex}}$ be the corresponding strong solution of
		\eqref{eq:system} on $[0,T]$, where $0<T<T_*$.
		For $0<\tau\leq T$, let $\bu_{h,j}$ be a numerical solution of
		\eqref{eq:fv} on $[0,\tau]$, and let $\bu^{\mathrm{ex}}_j$ be the
		cell-average projection defined in \eqref{eq:projection}.
		Let
		$\mathcal{K},\mathcal{K}_{*}\Subset\mathcal G$ be compact convex sets such
		that
		\begin{equation*}
			\mathcal{K}^{\mathrm{ex}}\subset\operatorname{int}\mathcal{K},
			\qquad
			\mathcal{K}\subset\operatorname{int}\mathcal{K}_{*}.
		\end{equation*}
		Here $\mathcal{K}^{\mathrm{ex}}\Subset\mathcal G$ is the compact convex
		set containing the range of $\bu^{\mathrm{ex}}$.
		Assume that
		\begin{equation}\label{eq:conditional-numerical-range}
			\bu_{h,j}(t)\in\mathcal{K},
			\qquad j\in\mathbb Z_N,\quad 0\leq t\leq\tau,
		\end{equation}
		and that Assumption~\ref{ass:entropy-stability} holds on
		$\mathcal{K}_{*}$.  Then there exists $h_0>0$, independent of $\tau$,
		such that, whenever $0<h\leq h_0$,
		\begin{equation*}
			\mathcal H_h(t)
			:=h\sum_{j\in\mathbb Z_N}
			\eta(\bu_{h,j}(t)\mid\bu^{\mathrm{ex}}_j(t))
		\end{equation*}
		satisfies
		\begin{equation}\label{eq:relative-entropy-inequality}
			\frac{\mathrm d}{\mathrm dt}\mathcal H_h(t)
			+\sum_j\mathcal P
			(\bu_{h,j},\bu^{\mathrm{ex}}_j+\be_{j+1})
			\leq C\mathcal H_h(t)+Ch^2,
			\qquad 0\leq t\leq\tau,
		\end{equation}
		where $C$ is independent of $h$ and $\tau$.  The dissipation terms
		are nonnegative.  The constant $C$ may depend on the supremum and
		Lipschitz bounds of $\bD$ on $\mathcal{K}_{*}\times\mathcal{K}_{*}$.
	\end{thrm}
	
	\begin{proof}
		We set
		\begin{equation*}
			\bw_j:=\DD\eta(\bu_{h,j})-\DD\eta(\bu^{\mathrm{ex}}_j),
			\qquad
			\bS_j:=\DD^2\eta(\bu^{\mathrm{ex}}_j).
		\end{equation*}
		By the definition of the relative entropy, we have
		\begin{align}
			\frac{\mathrm d}{\mathrm dt}\mathcal H_h
			=h\sum_j\left[
			\bw_j\cdot\frac{\mathrm d\bu_{h,j}}{\mathrm dt}
			-\be_j^{\mathsf T}\bS_j
			\frac{\mathrm d\bu^{\mathrm{ex}}_j}{\mathrm dt}
			\right].
			\label{eq:relative-entropy-derivative}
		\end{align}
		For brevity, let us write
		\begin{equation*}
			\widehat{\bff}_{j+\frac12}
			:=\widehat{\bff}(\bu_{h,j},\bu_{h,j+1}),
			\qquad
			\widehat{\bff}^{\,\mathrm{ex}}_{j+\frac12}
			:=\widehat{\bff}(\bu^{\mathrm{ex}}_j,\bu^{\mathrm{ex}}_{j+1}).
		\end{equation*}
		Substituting \eqref{eq:fv} and \eqref{eq:projected-equation} into
		\eqref{eq:relative-entropy-derivative}, we obtain
		\begin{align*}
			\frac{\mathrm d}{\mathrm dt}\mathcal H_h
			={}-\sum_j\bw_j\cdot
			\left(
			\widehat{\bff}_{j+\frac12}
			-\widehat{\bff}_{j-\frac12}
			\right)
			+\sum_j\be_j^{\mathsf T}\bS_j
			\left(
			\widehat{\bff}^{\,\mathrm{ex}}_{j+\frac12}
			-\widehat{\bff}^{\,\mathrm{ex}}_{j-\frac12}
			\right)
			-h\sum_j\be_j^{\mathsf T}\bS_j\br_j.
		\end{align*}
		Using periodic summation by parts, we obtain the exact decomposition
		\begin{equation}\label{eq:relative-entropy-decomposition}
			\frac{\mathrm d}{\mathrm dt}\mathcal H_h
			=\mathcal I+\mathcal R,
		\end{equation}
		where the \emph{interface term} $\mathcal I$ and the
		\emph{residual term} $\mathcal R$ are defined by
		\begin{align}
			\mathcal I
			&:=\sum_j\left[
			\jump{\bw}_{j+\frac12}\cdot\widehat{\bff}_{j+\frac12}
			-\jump{\bS\be}_{j+\frac12}\cdot
			\widehat{\bff}^{\,\mathrm{ex}}_{j+\frac12}
			\right],
			\label{eq:relative-interface-term}\\
			\mathcal R
			&:=-h\sum_j\be_j^{\mathsf T}\bS_j\br_j.
			\notag
		\end{align}
		We estimate these two terms separately.
		
		\medskip
		\noindent\textbf{Interface term.}
		By the definition \eqref{eq:numerical-entropy-production}, we have
		\begin{align*}
			\jump{\DD\eta(\bu_h)}_{j+\frac12}
			\cdot\widehat{\bff}_{j+\frac12}
			&=\jump{\psi(\bu_h)}_{j+\frac12}
			-\mathcal P(\bu_{h,j},\bu_{h,j+1}),\\
			\jump{\DD\eta(\bu^{\mathrm{ex}})}_{j+\frac12}
			\cdot\widehat{\bff}^{\,\mathrm{ex}}_{j+\frac12}
			&=\jump{\psi(\bu^{\mathrm{ex}})}_{j+\frac12}
			-\mathcal P(\bu^{\mathrm{ex}}_j,\bu^{\mathrm{ex}}_{j+1}).
		\end{align*}
		Substituting the definition of $\bw_j$ into
		\eqref{eq:relative-interface-term}, adding and subtracting
		$\widehat{\bff}^{\,\mathrm{ex}}_{j+\frac12}$, and using the two
		identities above, we can rewrite the interface term as
		\begin{align}
			\mathcal I
			={}&\sum_j\Big[
			\bigl(
			\jump{\DD\eta(\bu_h)}_{j+\frac12}
			-\jump{\DD\eta(\bu^{\mathrm{ex}})}_{j+\frac12}
			\bigr)\cdot\widehat{\bff}_{j+\frac12}
			-\jump{\bS\be}_{j+\frac12}
			\cdot\widehat{\bff}^{\,\mathrm{ex}}_{j+\frac12}
			\Big]\notag\\
			={}&\sum_j\Big[
			\jump{\DD\eta(\bu_h)}_{j+\frac12}
			\cdot\widehat{\bff}_{j+\frac12}
			-\jump{\DD\eta(\bu^{\mathrm{ex}})}_{j+\frac12}
			\cdot\widehat{\bff}^{\,\mathrm{ex}}_{j+\frac12}
			-\jump{\DD\eta(\bu^{\mathrm{ex}})}_{j+\frac12}
			\cdot\left(
			\widehat{\bff}_{j+\frac12}
			-\widehat{\bff}^{\,\mathrm{ex}}_{j+\frac12}
			\right)
			-\jump{\bS\be}_{j+\frac12}
			\cdot\widehat{\bff}^{\,\mathrm{ex}}_{j+\frac12}
			\Big]\notag\\
			={}&\sum_j\Big[
			\jump{\psi(\bu_h)}_{j+\frac12}
			-\mathcal P(\bu_{h,j},\bu_{h,j+1})
			-\jump{\psi(\bu^{\mathrm{ex}})}_{j+\frac12}
			+\mathcal P(\bu^{\mathrm{ex}}_j,\bu^{\mathrm{ex}}_{j+1})\notag\\
			&\qquad
			-\jump{\DD\eta(\bu^{\mathrm{ex}})}_{j+\frac12}
			\cdot\left(
			\widehat{\bff}_{j+\frac12}
			-\widehat{\bff}^{\,\mathrm{ex}}_{j+\frac12}
			\right)
			-\jump{\bS\be}_{j+\frac12}
			\cdot\widehat{\bff}^{\,\mathrm{ex}}_{j+\frac12}
			\Big]\notag\\
			={}&-\sum_j\Big[
			\mathcal P(\bu_{h,j},\bu_{h,j+1})
			-\mathcal P(\bu^{\mathrm{ex}}_j,\bu^{\mathrm{ex}}_{j+1})
			\Big]
			-\sum_j\jump{\DD\eta(\bu^{\mathrm{ex}})}_{j+\frac12}
			\cdot\left(
			\widehat{\bff}_{j+\frac12}
			-\widehat{\bff}^{\,\mathrm{ex}}_{j+\frac12}
			\right)
			-\sum_j\jump{\bS\be}_{j+\frac12}
			\cdot\widehat{\bff}^{\,\mathrm{ex}}_{j+\frac12}.
			\label{eq:interface-first-decomposition}
		\end{align}
		The last equality uses periodicity to cancel the two sums of
		entropy-potential differences.
		
		Since $\bD$ is only assumed to be locally Lipschitz-continuous, 
		we define the frozen flux variation at each interface by
		\begin{align}
			\mathcal L^{\bff}_{j+\frac12}
			:={}&\frac12\left[
			\DD\bff(\bu^{\mathrm{ex}}_j)\be_j
			+\DD\bff(\bu^{\mathrm{ex}}_{j+1})\be_{j+1}
			\right]
			-\bD(\bu^{\mathrm{ex}}_j,\bu^{\mathrm{ex}}_{j+1})
			\jump{\be}_{j+\frac12},
			\label{eq:frozen-flux-variation}
		\end{align}
		and the associated frozen dissipation variation by
		\begin{align}
			\mathcal L^{\mathcal P}_{j+\frac12}
			:={}
			\jump{\DD\psi(\bu^{\mathrm{ex}})\be}_{j+\frac12}
			-\jump{\bS\be}_{j+\frac12}\cdot
			\widehat{\bff}^{\,\mathrm{ex}}_{j+\frac12}
			-\jump{\DD\eta(\bu^{\mathrm{ex}})}_{j+\frac12}
			\cdot\mathcal L^{\bff}_{j+\frac12}.
			\label{eq:frozen-production-variation}
		\end{align}
		Adding and subtracting
		$\mathcal L^{\mathcal P}_{j+\frac12}$ in
		\eqref{eq:interface-first-decomposition}, we can write
		\begin{equation}\label{eq:interface-I1-I2}
			\mathcal I=\mathcal I_1+\mathcal I_2,
		\end{equation}
		where
		\begin{align*}
			\mathcal I_1
			&:=-\sum_j\left[
			\mathcal P(\bu_{h,j},\bu_{h,j+1})
			-\mathcal P(\bu^{\mathrm{ex}}_j,\bu^{\mathrm{ex}}_{j+1})
			-\mathcal L^{\mathcal P}_{j+\frac12}
			\right],\\
			\mathcal I_2
			&:=-\sum_j\Bigg\{
			\mathcal L^{\mathcal P}_{j+\frac12}
			+\jump{\DD\eta(\bu^{\mathrm{ex}})}_{j+\frac12}
			\cdot\left(
			\widehat{\bff}_{j+\frac12}
			-\widehat{\bff}^{\,\mathrm{ex}}_{j+\frac12}
			\right)
			+\jump{\bS\be}_{j+\frac12}
			\cdot\widehat{\bff}^{\,\mathrm{ex}}_{j+\frac12}
			\Bigg\}.
		\end{align*}
		With \eqref{eq:frozen-production-variation}, the last expression becomes
		\begin{align}
			\mathcal I_2
			={}&-\sum_j
			\jump{\DD\eta(\bu^{\mathrm{ex}})}_{j+\frac12}
			\cdot\left[
			\widehat{\bff}_{j+\frac12}
			-\widehat{\bff}^{\,\mathrm{ex}}_{j+\frac12}
			-\mathcal L^{\bff}_{j+\frac12}
			\right]
			-\sum_j
			\jump{\DD\psi(\bu^{\mathrm{ex}})\be}_{j+\frac12}\notag\\
			={}&-\sum_j
			\jump{\DD\eta(\bu^{\mathrm{ex}})}_{j+\frac12}
			\cdot\left[
			\widehat{\bff}_{j+\frac12}
			-\widehat{\bff}^{\,\mathrm{ex}}_{j+\frac12}
			-\mathcal L^{\bff}_{j+\frac12}
			\right].
			\label{eq:interface-I2-exact}
		\end{align}
		
		Below, we first estimate the dissipation remainder in $\mathcal I_1$
		and the flux remainder in $\mathcal I_2$ using abstract state variables,
		and then apply these estimates to the numerical solution.
		
		\medskip
		\noindent\textbf{Estimate of dissipation remainder.}
		We use the abstract state variables 
		\begin{equation*}
			\bz:=(\bz_L,\bz_R),
			\qquad
			\be:=(\be_L,\be_R),
			\qquad
			\bz^0:=(\bz_L,\bz_L),
		\end{equation*}
		and set
		\begin{equation*}
			\delta:=|\bz_R-\bz_L|,
			\qquad
			\varepsilon:=|\be_L|+|\be_R|.
		\end{equation*}
		We use the convention
		$\bz+\be=(\bz_L+\be_L,\bz_R+\be_R)$ and abbreviate
		$\bD(\bz)=\bD(\bz_L,\bz_R)$, with the analogous convention for
		$\bD(\bz+\be)$ and $\bD(\bz^0+\be)$.
		
		Let $\mathcal L^{\mathcal P}_{\bz}[\be]$ denote the frozen dissipation
		variation \eqref{eq:frozen-production-variation} written in abstract
		state variables.  Using \eqref{eq:production-decomposition}, we split
		the dissipation remainder into its central and viscous parts:
		\begin{equation}\label{eq:production-remainder-sum}
			\mathcal P(\bz+\be)-\mathcal P(\bz)
			-\mathcal L^{\mathcal P}_{\bz}[\be]
			=\mathcal R^{\mathrm c}(\bz,\be)
			+\mathcal R^{\mathrm v}(\bz,\be).
		\end{equation}
		Here
		\begin{align*}
			\mathcal R^{\mathrm c}(\bz,\be)
			&:=\mathcal P^{\mathrm c}(\bz+\be)
			-\mathcal P^{\mathrm c}(\bz)
			-\mathcal L^{\mathrm c}_{\bz}[\be],\\
			\mathcal R^{\mathrm v}(\bz,\be)
			&:=\mathcal P^{\mathrm v}(\bz+\be)
			-\mathcal P^{\mathrm v}(\bz)
			-\mathcal L^{\mathrm v}_{\bz}[\be],
		\end{align*}
		and
		\begin{equation*}
			\mathcal L^{\mathcal P}_{\bz}[\be]
			:=\mathcal L^{\mathrm c}_{\bz}[\be]
			+\mathcal L^{\mathrm v}_{\bz}[\be],
		\end{equation*}
		where
		\begin{align*}
			\mathcal L^{\mathrm c}_{\bz}[\be]
			:={}&\DD\psi(\bz_R)\cdot\be_R
			-\DD\psi(\bz_L)\cdot\be_L\\
			&-\left(
			\DD^2\eta(\bz_R)\be_R
			-\DD^2\eta(\bz_L)\be_L
			\right)\cdot\frac{\bff(\bz_L)+\bff(\bz_R)}2
			-\left(
			\DD\eta(\bz_R)-\DD\eta(\bz_L)
			\right)\cdot\frac12\left[
			\DD\bff(\bz_L)\be_L+\DD\bff(\bz_R)\be_R
			\right],\\
			\mathcal L^{\mathrm v}_{\bz}[\be]
			:={}&\left(
			\DD^2\eta(\bz_R)\be_R
			-\DD^2\eta(\bz_L)\be_L
			\right)\cdot\bD(\bz)(\bz_R-\bz_L)
			+\left(
			\DD\eta(\bz_R)-\DD\eta(\bz_L)
			\right)\cdot\bD(\bz)(\be_R-\be_L).
		\end{align*}
		
		Now we estimate the central and viscous remainders separately by bounding
		the difference between each remainder at $\bz$ and its value at the
		reference state $\bz^0$.
		
		For the central part,
		$\mathcal L^{\mathrm c}_{\bz}[\be]$ is the first variation of the
		smooth function $\mathcal P^{\mathrm c}$ at $\bz$ in the direction
		$\be$.  Taylor's formula with integral remainder gives
		\begin{align*}
			\mathcal R^{\mathrm c}(\bz,\be)
			=\int_0^1(1-s)
			\DD^2\mathcal P^{\mathrm c}(\bz+s\be)
			[\be,\be] \,\mathrm ds.
		\end{align*}
		Applying the same formula at $\bz^0$ yields
		\begin{align*}
			\mathcal R^{\mathrm c}(\bz,\be)
			-\mathcal R^{\mathrm c}(\bz^0,\be)
			=\int_0^1(1-s)
			\left[
			\DD^2\mathcal P^{\mathrm c}(\bz+s\be)
			-\DD^2\mathcal P^{\mathrm c}(\bz^0+s\be)
			\right][\be,\be] \,\mathrm ds.
		\end{align*}
		The two evaluation points differ by $(0,\bz_R-\bz_L)$.  Since
		$\DD^2\mathcal P^{\mathrm c}$ is Lipschitz-continuous, 
		\begin{equation}\label{eq:central-remainder-comparison}
			|\mathcal R^{\mathrm c}(\bz,\be)
			-\mathcal R^{\mathrm c}(\bz^0,\be)|
			\leq C\delta\varepsilon^2.
		\end{equation}
		Moreover,
		\begin{equation*}
			\mathcal P^{\mathrm c}(\bz^0)
			=\mathcal P^{\mathrm c}(\bz_L,\bz_L)=0,
			\qquad
			\mathcal L^{\mathrm c}_{\bz^0}[\be]
			=\DD\mathcal P^{\mathrm c}(\bz^0)[\be]=0.
		\end{equation*}
		The first identity follows from the definition, while the second follows
		from $\DD\psi(\bz_L)=\DD^2\eta(\bz_L)\bff(\bz_L)$.  Consequently,
		\begin{equation}\label{eq:central-remainder-diagonal}
			\mathcal R^{\mathrm c}(\bz^0,\be)
			=\mathcal P^{\mathrm c}(\bz_L+\be_L,
			\bz_L+\be_R).
		\end{equation}
		Together, \eqref{eq:central-remainder-comparison} and
		\eqref{eq:central-remainder-diagonal} imply
		\begin{equation}\label{eq:central-remainder-final}
			\mathcal R^{\mathrm c}(\bz,\be)
			=\mathcal P^{\mathrm c}(\bz_L+\be_L,
			\bz_L+\be_R)
			+O(\delta\varepsilon^2).
		\end{equation}
		
		For the viscous part, 
		\begin{align*}
			\mathcal L^{\mathrm v}_{\bz}[\be]
			=\left(
			\DD^2\eta(\bz_R)\be_R
			-\DD^2\eta(\bz_L)\be_L
			\right)\cdot\bD(\bz)(\bz_R-\bz_L)
			+\left(
			\DD\eta(\bz_R)-\DD\eta(\bz_L)
			\right)\cdot\bD(\bz)(\be_R-\be_L).
		\end{align*}
		Substituting this expression into the definition of
		$\mathcal R^{\mathrm v}$, we find
		\begin{align}
			\mathcal R^{\mathrm v}(\bz,\be)
			={}&\bigl(
			\DD\eta(\bz_R+\be_R)-\DD\eta(\bz_L+\be_L)
			\bigr)
			\cdot\bD(\bz+\be)
			\bigl((\bz_R+\be_R)-(\bz_L+\be_L)\bigr)\notag\\
			&-\bigl(\DD\eta(\bz_R)-\DD\eta(\bz_L)\bigr)
			\cdot\bD(\bz)(\bz_R-\bz_L)\notag\\
			&-\left(
			\DD^2\eta(\bz_R)\be_R
			-\DD^2\eta(\bz_L)\be_L
			\right)\cdot\bD(\bz)(\bz_R-\bz_L)\notag\\
			&-\bigl(\DD\eta(\bz_R)-\DD\eta(\bz_L)\bigr)
			\cdot\bD(\bz)(\be_R-\be_L).
			\label{eq:viscous-remainder-expanded}
		\end{align}
		At the reference state $\bz^0=(\bz_L,\bz_L)$, the two
		terms containing $\bz_R-\bz_L$ vanish, and the entropy-variable
		difference in the last term is zero.  Therefore
		\begin{align}
			\mathcal R^{\mathrm v}(\bz^0,\be)
			=\bigl(
			\DD\eta(\bz_L+\be_R)-\DD\eta(\bz_L+\be_L)
			\bigr)
			\cdot\bD(\bz^0+\be)(\be_R-\be_L)
			=\mathcal P^{\mathrm v}
			(\bz_L+\be_L,\bz_L+\be_R).
			\label{eq:viscous-remainder-diagonal}
		\end{align}
		
		To compare \eqref{eq:viscous-remainder-expanded} and
		\eqref{eq:viscous-remainder-diagonal}, we subtract and rearrange the terms:
		\begin{align}
			&\mathcal R^{\mathrm v}(\bz,\be)
			-\mathcal R^{\mathrm v}(\bz^0,\be)\notag\\
			={}&\bigl(
			\DD\eta(\bz_R+\be_R)-\DD\eta(\bz_L+\be_L)
			\bigr)\cdot\bD(\bz+\be)(\bz_R-\bz_L)\notag\\
			&-\bigl(\DD\eta(\bz_R)-\DD\eta(\bz_L)\bigr)
			\cdot\bD(\bz)(\bz_R-\bz_L)\notag\\
			&-\left(
			\DD^2\eta(\bz_R)\be_R
			-\DD^2\eta(\bz_L)\be_L
			\right)\cdot\bD(\bz)(\bz_R-\bz_L)\notag\\
			&+\bigl(
			\DD\eta(\bz_R+\be_R)-\DD\eta(\bz_L+\be_L)
			\bigr)\cdot\bD(\bz+\be)(\be_R-\be_L)\notag\\
			&-\bigl(\DD\eta(\bz_R)-\DD\eta(\bz_L)\bigr)
			\cdot\bD(\bz)(\be_R-\be_L)\notag\\
			&-\bigl(
			\DD\eta(\bz_L+\be_R)-\DD\eta(\bz_L+\be_L)
			\bigr)\cdot\bD(\bz^0+\be)(\be_R-\be_L)\notag\\
			={}&\Big[
			\DD\eta(\bz_R+\be_R)-\DD\eta(\bz_L+\be_L)
			-\DD\eta(\bz_R)+\DD\eta(\bz_L)
			-\DD^2\eta(\bz_R)\be_R
			+\DD^2\eta(\bz_L)\be_L
			\Big]\cdot\bD(\bz+\be)(\bz_R-\bz_L)\notag\\
			&+\Big[
			\DD\eta(\bz_R+\be_R)-\DD\eta(\bz_R)
			-\DD\eta(\bz_L+\be_R)+\DD\eta(\bz_L)
			\Big]
			\cdot\bD(\bz+\be)(\be_R-\be_L)\notag\\
			&+\bigl(\DD\eta(\bz_R)-\DD\eta(\bz_L)\bigr)
			\cdot\bigl[\bD(\bz+\be)-\bD(\bz)\bigr](\bz_R-\bz_L)\notag\\
			&+\left(
			\DD^2\eta(\bz_R)\be_R
			-\DD^2\eta(\bz_L)\be_L
			\right)\cdot
			\bigl[\bD(\bz+\be)-\bD(\bz)\bigr](\bz_R-\bz_L)\notag\\
			&+\bigl(\DD\eta(\bz_R)-\DD\eta(\bz_L)\bigr)
			\cdot\bigl[\bD(\bz+\be)-\bD(\bz)\bigr](\be_R-\be_L)\notag\\
			&+\bigl(
			\DD\eta(\bz_L+\be_R)-\DD\eta(\bz_L+\be_L)
			\bigr)
			\cdot
			\bigl[\bD(\bz+\be)-\bD(\bz^0+\be)\bigr]
			(\be_R-\be_L).
			\label{eq:viscous-remainder-difference}
		\end{align}
		The first bracket is a second-order Taylor remainder in
		$(\be_L,\be_R)$ and is bounded by $C\varepsilon^2$.  The second
		bracket can be written as
		\begin{equation*}
			\int_0^1\left[
			\DD^2\eta(\bz_R+s\be_R)
			-\DD^2\eta(\bz_L+s\be_R)
			\right]\be_R\,\mathrm ds,
		\end{equation*}
		and is therefore bounded by $C\delta\varepsilon$.  Moreover, the
		mean-value theorem and local Lipschitz continuity of $\bD$ give
		\begin{align*}
			|\DD\eta(\bz_R)-\DD\eta(\bz_L)|&\leq C\delta,\\
			|\DD^2\eta(\bz_R)\be_R
			-\DD^2\eta(\bz_L)\be_L|&\leq C\varepsilon,\\
			|\DD\eta(\bz_L+\be_R)-\DD\eta(\bz_L+\be_L)|
			&\leq C\varepsilon,\\
			|\bD(\bz+\be)-\bD(\bz)|&\leq C\varepsilon,\\
			|\bD(\bz+\be)-\bD(\bz^0+\be)|&\leq C\delta.
		\end{align*}
		Using also
		$|\bz_R-\bz_L|=\delta$ and
		$|\be_R-\be_L|\leq\varepsilon$, each term on the right-hand side of
		\eqref{eq:viscous-remainder-difference} is bounded by either
		$C\delta\varepsilon^2$ or $C\delta^2\varepsilon$.  Hence
		\begin{equation*}
			|\mathcal R^{\mathrm v}(\bz,\be)
			-\mathcal R^{\mathrm v}(\bz^0,\be)|
			\leq C\delta\varepsilon^2+C\delta^2\varepsilon.
		\end{equation*}
		Together with \eqref{eq:viscous-remainder-diagonal}, this yields
		\begin{equation}\label{eq:viscous-remainder-final}
			\mathcal R^{\mathrm v}(\bz,\be)
			=\mathcal P^{\mathrm v}(\bz_L+\be_L,
			\bz_L+\be_R)
			+O(\delta\varepsilon^2+\delta^2\varepsilon).
		\end{equation}
		Adding \eqref{eq:central-remainder-final} and
		\eqref{eq:viscous-remainder-final} and using
		\eqref{eq:production-remainder-sum}, we conclude that
		\begin{align}
			\mathcal P(\bz+\be)-\mathcal P(\bz)
			-\mathcal L^{\mathcal P}_{\bz}[\be]
			\geq
			\mathcal P(\bz_L+\be_L,\bz_L+\be_R)
			-C\delta\varepsilon^2-C\delta^2\varepsilon.
			\label{eq:matrix-production-remainder}
		\end{align}
		
		\medskip
		\noindent\textbf{Estimate of flux remainder.}
		We now estimate the flux remainder in the expression
		\eqref{eq:interface-I2-exact} for $\mathcal I_2$.
		Using the same abstract states $\bz$ and perturbations $\be$, define
		\begin{equation*}
			\mathcal L^{\bff}_{\bz}[\be]
			:=\frac12\left[
			\DD\bff(\bz_L)\be_L+\DD\bff(\bz_R)\be_R
			\right]
			-\bD(\bz)(\be_R-\be_L).
		\end{equation*}
		For the centered part of the numerical flux, Taylor's formula gives
		\begin{align*}
			\frac12\Big[
			\bff(\bz_L+\be_L)-\bff(\bz_L)-\DD\bff(\bz_L)\be_L
			+\bff(\bz_R+\be_R)-\bff(\bz_R)-\DD\bff(\bz_R)\be_R
			\Big]
			=O(\varepsilon^2).
		\end{align*}
		For the viscous part, the exact identity
		\begin{align*}
			&\bD(\bz+\be)
			\bigl[(\bz_R-\bz_L)+(\be_R-\be_L)\bigr]
			-\bD(\bz)(\bz_R-\bz_L)
			-\bD(\bz)(\be_R-\be_L)\\
			&\qquad=
			\bigl[\bD(\bz+\be)-\bD(\bz)\bigr]
			\bigl[(\bz_R-\bz_L)+(\be_R-\be_L)\bigr]
		\end{align*}
		shows, by local Lipschitz continuity of $\bD$, that
		\begin{align*}
			\left|
			\bD(\bz+\be)
			\bigl[(\bz_R-\bz_L)+(\be_R-\be_L)\bigr]
			-\bD(\bz)(\bz_R-\bz_L)
			-\bD(\bz)(\be_R-\be_L)
			\right|
			\leq C\delta\varepsilon+C\varepsilon^2.
		\end{align*}
		Therefore,
		\begin{align}
			\left|
			\widehat{\bff}(\bz+\be)-\widehat{\bff}(\bz)
			-\mathcal L^{\bff}_{\bz}[\be]
			\right|
			\leq C\varepsilon^2+C\delta\varepsilon.
			\label{eq:matrix-flux-remainder}
		\end{align}
		
		We now apply these two estimates of $\mathcal I_1$ and $\mathcal I_2$ to the numerical solution and
		the projected exact solution at each cell interface
		$x_{j+\frac12}$.  Specifically, take
		\begin{equation*}
			\bz_L=\bu^{\mathrm{ex}}_j,
			\qquad
			\bz_R=\bu^{\mathrm{ex}}_{j+1},
			\qquad
			\be_L=\be_j,
			\qquad
			\be_R=\be_{j+1}.
		\end{equation*}
		Then
		\begin{equation*}
			\delta=|\jump{\bu^{\mathrm{ex}}}_{j+\frac12}|,
			\qquad
			\varepsilon=|\be_j|+|\be_{j+1}|,
		\end{equation*}
		and
		\begin{equation*}
			\bz_L+\be_L=\bu_{h,j},
			\qquad
			\bz_L+\be_R=\bu^{\mathrm{ex}}_j+\be_{j+1},
		\end{equation*}
		and their difference is exactly
		\begin{equation*}
			(\bz_L+\be_R)-(\bz_L+\be_L)
			=\be_{j+1}-\be_j
			=\jump{\be}_{j+\frac12}.
		\end{equation*}
		Substituting the above states into
		\eqref{eq:matrix-production-remainder}, we obtain
		\begin{align*}
			&\mathcal P(\bu_{h,j},\bu_{h,j+1})
			-\mathcal P(\bu^{\mathrm{ex}}_j,\bu^{\mathrm{ex}}_{j+1})
			-\mathcal L^{\mathcal P}_{j+\frac12}\notag\\
			&\quad\geq
			\mathcal P(\bu_{h,j},\bu^{\mathrm{ex}}_j+\be_{j+1})
			-C|\jump{\bu^{\mathrm{ex}}}_{j+\frac12}|
			(|\be_j|^2+|\be_{j+1}|^2)
			-C|\jump{\bu^{\mathrm{ex}}}_{j+\frac12}|^2
			(|\be_j|+|\be_{j+1}|).
		\end{align*}
		The dissipation term on the right-hand side is nonnegative.  Indeed,
		\begin{equation*}
			|\bu^{\mathrm{ex}}_j+\be_{j+1}-\bu_{h,j+1}|
			=|\bu^{\mathrm{ex}}_j-\bu^{\mathrm{ex}}_{j+1}|
			\leq Ch.
		\end{equation*}
		Since $\mathcal{K}\subset\operatorname{int}\mathcal{K}_{*}$, both states
		belong to $\mathcal{K}_{*}$ for all sufficiently small $h$.  Assumption~\ref{ass:entropy-stability} therefore
		implies
		\begin{equation*}
			\mathcal P(\bz_L+\be_L,\bz_L+\be_R)
			=\mathcal P(\bu_{h,j},\bu^{\mathrm{ex}}_j+\be_{j+1})
			\geq0.
		\end{equation*}
		Consequently,
		\begin{align}
			\mathcal I_1
			\leq{}-\sum_j\mathcal P
			(\bu_{h,j},\bu^{\mathrm{ex}}_j+\be_{j+1})
			+C\sum_j|\jump{\bu^{\mathrm{ex}}}_{j+\frac12}|
			(|\be_j|^2+|\be_{j+1}|^2)
			+C\sum_j|\jump{\bu^{\mathrm{ex}}}_{j+\frac12}|^2
			(|\be_j|+|\be_{j+1}|).
			\label{eq:I1-estimate}
		\end{align}
		On the other hand,
		\begin{equation*}
			|\jump{\DD\eta(\bu^{\mathrm{ex}})}_{j+\frac12}|
			\leq C|\jump{\bu^{\mathrm{ex}}}_{j+\frac12}|.
		\end{equation*}
		Applying \eqref{eq:matrix-flux-remainder} to
		\eqref{eq:interface-I2-exact}, we derive
		\begin{align}
			|\mathcal I_2|
			\leq{}C\sum_j|\jump{\bu^{\mathrm{ex}}}_{j+\frac12}|
			(|\be_j|^2+|\be_{j+1}|^2)
			+C\sum_j|\jump{\bu^{\mathrm{ex}}}_{j+\frac12}|^2
			(|\be_j|+|\be_{j+1}|).
			\label{eq:I2-estimate}
		\end{align}
		Combining \eqref{eq:interface-I1-I2},
		\eqref{eq:I1-estimate}, and \eqref{eq:I2-estimate} yields
		\begin{align*}
			\mathcal I
			\leq{}-\sum_j\mathcal P
			(\bu_{h,j},\bu^{\mathrm{ex}}_j+\be_{j+1})
			+C\sum_j|\jump{\bu^{\mathrm{ex}}}_{j+\frac12}|
			(|\be_j|^2+|\be_{j+1}|^2)
			+C\sum_j|\jump{\bu^{\mathrm{ex}}}_{j+\frac12}|^2
			(|\be_j|+|\be_{j+1}|).
		\end{align*}
		Since the exact solution is smooth, 
		\begin{equation*}
			|\jump{\bu^{\mathrm{ex}}}_{j+\frac12}|
			\leq h\|\partial_x\bu^{\mathrm{ex}}(t)\|_{L^\infty}
			\leq Ch.
		\end{equation*}
		Then, 
		\begin{align*}
			\sum_j|\jump{\bu^{\mathrm{ex}}}_{j+\frac12}|
			(|\be_j|^2+|\be_{j+1}|^2)
			\leq Ch\sum_j|\be_j|^2
			\leq C\mathcal H_h.
		\end{align*}
		For the last term, the Cauchy--Schwarz
		inequality and the Young inequality give
		\begin{align*}
			\sum_j|\jump{\bu^{\mathrm{ex}}}_{j+\frac12}|^2
			(|\be_j|+|\be_{j+1}|)
			\leq Ch^2\sum_j|\be_j|
			\leq Ch^2
			\left(\sum_j1\right)^{1/2}
			\left(\sum_j|\be_j|^2\right)^{1/2}
			\leq Ch\mathcal H_h^{1/2}
			\leq C\mathcal H_h+Ch^2.
		\end{align*}
		Combining the above estimates, we obtain
		\begin{equation}\label{eq:relative-interface-final}
			\mathcal I
			\leq-\sum_j\mathcal P
			(\bu_{h,j},\bu^{\mathrm{ex}}_j+\be_{j+1})
			+C\mathcal H_h+Ch^2.
		\end{equation}
		
		\medskip
		\noindent\textbf{Residual term.}
		We estimate the residual term $\mathcal R$ in
		\eqref{eq:relative-entropy-decomposition} using the truncation-error
		bound from Lemma~\ref{lem:truncation}.
		The matrices $\bS_j$ are uniformly bounded. Hence,
		\begin{align*}
			|\mathcal R|
			\leq Ch\sum_j|\be_j||\br_j|
			\leq C h\sum_j|\be_j|^2
			+C h\sum_j|\br_j|^2
			\leq C\mathcal H_h
			+C h\sum_j|\br_j|^2.
		\end{align*}
		Combining this estimate with
		\eqref{eq:relative-entropy-decomposition},
		\eqref{eq:relative-interface-final}, and
		\eqref{eq:truncation-discrete-l2} proves
		\eqref{eq:relative-entropy-inequality}.
	\end{proof}
	
	\subsection{Error estimates in \texorpdfstring{$L^\infty(0,T;L^2(\mathbb T))$}{L-infinity(0,T; L2(T))} norm}
	\label{sec:optimal-estimate-bootstrap}
	
	We now prove that the assumption
	\eqref{eq:conditional-numerical-range} can be removed for the
	one-dimensional result by applying a bootstrap argument.
	
	\begin{thrm}\label{thm:main}
		Let $\bu_0\in H^s(\mathbb T;\mathbb R^m)$ for an integer $s\geq4$, and
		let $\bu^{\mathrm{ex}}$ be the corresponding strong solution of
		\eqref{eq:system} on $[0,T]$, where $0<T<T_*$.  Let
		$\bD$ satisfy \eqref{eq:matrix-viscosity-regularity}.  Let
		$\mathcal{K}_{*}\Subset\mathcal G$ be a compact convex set such that
		$\mathcal{K}^{\mathrm{ex}}\subset\operatorname{int}\mathcal{K}_{*}$.
		Suppose that Assumption~\ref{ass:entropy-stability} holds on
		$\mathcal{K}_{*}$.  Then there exist a compact convex set
		$\mathcal{K}\Subset\mathcal G$ and $h_0>0$ such that
		$\mathcal{K}^{\mathrm{ex}}\subset\operatorname{int}\mathcal{K}$ and
		$\mathcal{K}\subset\operatorname{int}\mathcal{K}_{*}$,
		and, whenever
		$0<h\leq h_0$, the numerical solution $\bu_{h,j}$ of \eqref{eq:fv} is
		defined on $[0,T]$, remains in $\mathcal{K}$, and satisfies
		\begin{equation}\label{eq:optimal}
			\sup_{0\leq t\leq T}
			\|\bu_h(t)-\bu^{\mathrm{ex}}(t)\|_{L^2(\mathbb T)}
			\leq Ch.
		\end{equation}
		The constant may depend on the supremum and Lipschitz bounds of $\bD$
		on $\mathcal{K}_{*}\times\mathcal{K}_{*}$.
	\end{thrm}
	
	\begin{proof}
		Since $\mathcal{K}^{\mathrm{ex}}$ is compact and
		$\mathcal{K}^{\mathrm{ex}}\subset\operatorname{int}\mathcal{K}_{*}$, we may choose
		\begin{equation*}
			0<2\delta_{\mathcal{K}}
			<\operatorname{dist}(\mathcal{K}^{\mathrm{ex}},\partial\mathcal{K}_{*})
		\end{equation*}
		and define
		\begin{equation*}
			\mathcal{K}
			:=\mathcal{K}^{\mathrm{ex}}+\overline{B_{\delta_{\mathcal{K}}}(0)}.
		\end{equation*}
		Then \(\mathcal{K}\) is compact and convex,
		\begin{equation*}
			\mathcal{K}^{\mathrm{ex}}\subset\operatorname{int}\mathcal{K},
			\qquad
			\mathcal{K}\subset\operatorname{int}\mathcal{K}_{*},
		\end{equation*}
		and
		\begin{equation}\label{eq:separation-distance}
			\operatorname{dist}(\mathcal{K}^{\mathrm{ex}},\partial\mathcal{K})
			=\delta_{\mathcal{K}}>0.
		\end{equation}
		
		Since the right-hand side of \eqref{eq:fv} is locally Lipschitz-continuous as long
		as all cell values remain in \(\mathcal G\), the initial data
		\eqref{eq:cell-average-initialization} determine a unique local
		solution.  Moreover, the initial data satisfy
		\begin{equation*}
			\bu_{h,j}(0)\in\mathcal{K}^{\mathrm{ex}}\subset\operatorname{int}\mathcal{K}
			\qquad\text{for every }j.
		\end{equation*}
		Starting from this local solution, define the first-exit time
		\begin{equation*}
			\tau_h:=\sup\left\{\tau\in[0,T]:
			\begin{array}{l}
				\text{the numerical solution is defined on $[0,\tau]$, and}\\
				\bu_{h,j}(t)\in\operatorname{int}\mathcal{K}
				\text{ for every $j$ and $0\leq t<\tau$}
			\end{array}
			\right\}.
		\end{equation*}
		The initial data lie in the interior of \(\mathcal{K}\), hence
		\(\tau_h>0\).  As long as all cell values remain in the compact set
		\(\mathcal{K}\Subset\mathcal G\), the standard continuation theorem for
		ordinary differential equations extends the numerical solution.
		Consequently, if \(\tau_h<T\), then the solution is defined at
		\(t=\tau_h\), and there is at least one index \(j_*\) such that
		\begin{equation}\label{eq:first-exit-boundary}
			\bu_{h,j_*}(\tau_h)\in\partial\mathcal{K}.
		\end{equation}
		
		For every \(0<\tau<\tau_h\), the conditional range assumption
		\eqref{eq:conditional-numerical-range} holds on \([0,\tau]\).  Hence
		Theorem~\ref{thm:relative-entropy}, Lemma~\ref{lem:truncation}, and
		\eqref{eq:truncation-discrete-l2}, after dropping the nonnegative
		dissipation terms, give
		\begin{equation*}
			\frac{\mathrm d}{\mathrm dt}\mathcal H_h(t)
			\leq C\mathcal H_h(t)+Ch^2,
			\qquad 0\leq t\leq\tau.
		\end{equation*}
		The cell-average initialization satisfies
		\begin{equation*}
			\mathcal H_h(0)
			=h\sum_j\eta(\bu_{h,j}(0)\mid\bu^{\mathrm{ex}}_j(0))=0.
		\end{equation*}
		Gronwall's inequality therefore yields
		\begin{equation}\label{eq:relative-bound-before-exit}
			\mathcal H_h(t)\leq Ch^2,
			\qquad 0\leq t\leq\tau<\tau_h,
		\end{equation}
		where the constant is independent of \(\tau\) and \(\tau_h\).  By
		continuity, \eqref{eq:relative-bound-before-exit} also holds at
		\(t=\tau_h\) whenever \(\tau_h<T\).
		
		We now prove that $\tau_h=T$ for the first-exit time. 
		Suppose, for contradiction, that
		\(\tau_h<T\).  By \eqref{eq:first-exit-boundary},
		\eqref{eq:projected-exact-range}, and
		\eqref{eq:separation-distance}, we have
		\begin{equation*}
			|\bu_{h,j_*}(\tau_h)-\bu^{\mathrm{ex}}_{j_*}(\tau_h)|
			\geq\delta_{\mathcal{K}}.
		\end{equation*}
		Indeed, \(\bu^{\mathrm{ex}}_{j_*}(\tau_h)\in\mathcal{K}^{\mathrm{ex}}\), whereas
		\(\bu_{h,j_*}(\tau_h)\in\partial\mathcal{K}\), and the distance from
		\(\mathcal{K}^{\mathrm{ex}}\) to \(\partial\mathcal{K}\) is
		\(\delta_{\mathcal{K}}\).  
		Using only the contribution
		on the cell \(I_{j_*}\), we then obtain
		\begin{align*}
			\mathcal H_h(\tau_h)
			=h\sum_j
			\eta(\bu_{h,j}(\tau_h)\mid\bu^{\mathrm{ex}}_j(\tau_h))
			\geq h\,
			\eta(\bu_{h,j_*}(\tau_h)\mid
			\bu^{\mathrm{ex}}_{j_*}(\tau_h))
			\geq c_\eta h
			|\bu_{h,j_*}(\tau_h)-\bu^{\mathrm{ex}}_{j_*}(\tau_h)|^2
			\geq c_\eta\delta_{\mathcal{K}}^2h.
		\end{align*}
		This lower bound contradicts \eqref{eq:relative-bound-before-exit}
		for all \(0<h\leq h_0\), provided \(h_0>0\) is chosen sufficiently
		small that \(Ch_0<c_\eta\delta_{\mathcal{K}}^2\).
		Therefore \(\tau_h=T\).  In particular, the
		numerical solution is defined on the whole interval \([0,T]\), remains
		in \(\mathcal{K}\), and
		\begin{equation}\label{eq:relative-bound-global}
			\sup_{0\leq t\leq T}\mathcal H_h(t)\leq Ch^2.
		\end{equation}
		
		Finally, we present the error estimate.
		The projection of the exact solution satisfies
		\begin{equation*}
			\|\Pi_h\bu^{\mathrm{ex}}(t)-\bu^{\mathrm{ex}}(t)\|_{L^2(\mathbb T)}
			\leq Ch\|\partial_x\bu^{\mathrm{ex}}(t)\|_{L^2(\mathbb T)}.
		\end{equation*}
		Moreover, by \eqref{eq:entropy-equivalence} and
		\eqref{eq:relative-bound-global}, we have
		\begin{align*}
			\|\bu_h(t)-\Pi_h\bu^{\mathrm{ex}}(t)\|_{L^2(\mathbb T)}^2
			=h\sum_j|\bu_{h,j}(t)-\bu^{\mathrm{ex}}_j(t)|^2
			\leq C\mathcal H_h(t)
			\leq Ch^2.
		\end{align*}
		Therefore
		\begin{align*}
			\|\bu_h(t)-\bu^{\mathrm{ex}}(t)\|_{L^2(\mathbb T)}
			\leq
			\|\bu_h(t)-\Pi_h\bu^{\mathrm{ex}}(t)\|_{L^2(\mathbb T)}
			+\|\Pi_h\bu^{\mathrm{ex}}(t)-\bu^{\mathrm{ex}}(t)\|_{L^2(\mathbb T)}
			\leq Ch,
		\end{align*}
		uniformly for \(0\leq t\leq T\), which proves \eqref{eq:optimal}.
	\end{proof}
	
	\subsection{Error estimates for the discrete gradient}
	\label{sec:coercive-error-estimates}
	
	In this section, we use the following coercivity assumption to control jumps of the numerical solution across cell interfaces and then derive error estimates for the discrete gradient. 
	
	\begin{Assumption}[\textbf{Coercivity}]
		\label{ass:entropy-production-coercivity}
		Let $\mathcal{K}\Subset\mathcal G$ be compact and convex.  There is
		a constant $C_{\mathrm{coe}}>0$, independent of $h$, such that the
		numerical entropy dissipation satisfies
		\begin{equation}\label{eq:uniform-entropy-dissipation}
			\mathcal P(\ba,\bb)
			\geq C_{\mathrm{coe}}|\bb-\ba|^2,
			\qquad \ba,\bb\in\mathcal{K}.
		\end{equation}
	\end{Assumption}
	
	The entropy balance from Section~\ref{sec:scheme-entropy-stability}
	yields a weak-BV estimate under the coercivity condition
	\eqref{eq:uniform-entropy-dissipation}.
	More precisely, it implies
	\begin{equation*}
		\frac{\mathrm d}{\mathrm dt}
		\left[h\sum_j\eta(\bu_{h,j})\right]
		+C_{\mathrm{coe}}\sum_j
		|\bu_{h,j+1}-\bu_{h,j}|^2\leq0.
	\end{equation*}
	In particular,
	\begin{equation*}
		C_{\mathrm{coe}}\int_0^\tau\sum_j
		|\bu_{h,j+1}(t)-\bu_{h,j}(t)|^2\,\mathrm dt
		\leq
		h\sum_j\eta(\bu_{h,j}(0))
		-h\sum_j\eta(\bu_{h,j}(\tau))
		\leq C,
	\end{equation*}
	where $C$ is independent of $h$ and $\tau$.
	
	For $\bw_h\in[Q_h]^m$, we define the forward discrete gradient by
	\begin{equation*}
		(D_h\bw_h)|_{I_j}:=\frac{\bw_{j+1}-\bw_j}{h},
		\qquad j\in\mathbb Z_N.
	\end{equation*}
	
	\begin{crllr}[\textbf{Error estimates for the discrete gradient}]
		Under the assumptions of Theorem~\ref{thm:main}, suppose in addition
		that Assumption~\ref{ass:entropy-production-coercivity} holds on
		$\mathcal{K}_{*}$ with coercivity constant $C_{\mathrm{coe}}>0$.
		Then, for sufficiently small $h$, there is a
		constant $C>0$, independent of $h$, such that
		\begin{equation}\label{eq:coercive-error-jump-global}
			\|D_h\bu_h-\partial_x\bu^{\mathrm{ex}}\|_{L^2(0,T;L^2(\mathbb T))}
			\leq Ch^{1/2}.
		\end{equation}
		The constant $C$ may depend on $C_{\mathrm{coe}}^{-1}$.
	\end{crllr}
	
	\begin{proof}
		We denote the error in the numerical solution by
		\begin{equation*}
			\be_h:=\bu_h-\Pi_h\bu^{\mathrm{ex}}.
		\end{equation*}
		The two states in the dissipation term of
		\eqref{eq:relative-entropy-inequality} belong to $\mathcal{K}_{*}$ and
		their difference is $\jump{\be}_{j+\frac12}$.  Hence the coercivity assumption yields
		\begin{equation*}
			C_{\mathrm{coe}}h\|D_h\be_h(t)\|_{L^2(\mathbb T)}^2
			=C_{\mathrm{coe}}\sum_j|\jump{\be}_{j+\frac12}|^2
			\leq\sum_j\mathcal P(\bu_{h,j},\bu^{\mathrm{ex}}_j+\be_{j+1}).
		\end{equation*}
		Integrating \eqref{eq:relative-entropy-inequality} and using
		$\mathcal H_h(0)=0$, $\mathcal H_h(T)\geq0$, and the
		estimate~\eqref{eq:relative-bound-global}, we obtain
		\begin{equation*}
			C_{\mathrm{coe}}h\int_0^T\|D_h\be_h(t)\|_{L^2(\mathbb T)}^2\,\mathrm dt
			\leq C\int_0^T\mathcal H_h(t)\,\mathrm dt+CTh^2
			\leq Ch^2.
		\end{equation*}
		Consequently, 
		$\|D_h\be_h\|_{L^2(0,T;L^2(\mathbb T))}
		\leq C C_{\mathrm{coe}}^{-1/2}h^{1/2}$.
		The cell-average projection and the forward difference satisfy
		\begin{equation*}
			\|D_h\Pi_h\bu^{\mathrm{ex}}(t)-\partial_x\bu^{\mathrm{ex}}(t)\|_{L^2(\mathbb T)}
			\leq Ch\|\partial_{xx}\bu^{\mathrm{ex}}(t)\|_{L^2(\mathbb T)}.
		\end{equation*}
		Integrating this estimate in time and using
		$D_h\bu_h=D_h\be_h+D_h\Pi_h\bu^{\mathrm{ex}}$, we then prove \eqref{eq:coercive-error-jump-global}.
	\end{proof}
	
	\begin{rmrk}[\textbf{Enforcing coercivity}]
		Coercivity of the Lax--Friedrichs scheme for the isentropic Euler
		system is established in
		\cite[Chapter~9]{FeireislEtAl2021}.
		In general, if coercivity does not hold, we can achieve it by the simple modification
		\begin{equation*}
			\widehat{\bff}_\varepsilon(\ba,\bb)
			:=\widehat{\bff}(\ba,\bb)-\varepsilon(\bb-\ba),
		\end{equation*}
		where $\varepsilon>0$ is arbitrarily small but fixed.
		Indeed, for all $\ba,\bb$ in a compact convex set $\mathcal{K}\Subset\mathcal G$,
		\begin{align*}
			\mathcal P_\varepsilon(\ba,\bb)
			=\mathcal P(\ba,\bb)
			+\varepsilon\bigl(\DD\eta(\bb)-\DD\eta(\ba)\bigr)\cdot(\bb-\ba)
			\geq\varepsilon\lambda|\bb-\ba|^2,
		\end{align*}
		where
		\begin{equation*}
			\lambda
			:=\min_{\bu\in\mathcal{K}}
			\lambda_{\min}\bigl(\DD^2\eta(\bu)\bigr)>0.
		\end{equation*}
		Thus Assumption~\ref{ass:entropy-production-coercivity} holds with
		$C_{\mathrm{coe}}=\varepsilon\lambda$.
	\end{rmrk}

	\section{Multi-dimensional extension}\label{sec:multidimensional}
	In this section, we extend the preceding optimal-order error estimates
	to multi-dimensional hyperbolic conservation laws.
	
	Let $d\geq2$ denote the spatial dimension.
	We consider the multi-dimensional hyperbolic conservation law
	\begin{equation}\label{eq:system-multi}
		\partial_t\bu+\sum_{k=1}^d\partial_{x_k}\bff^k(\bu)=0,
	\end{equation}
	with the initial condition
	\begin{equation*}
		\bu(0,x)=\bu_0(x),
		\qquad x\in\mathbb T^d.
	\end{equation*}
	Assume that there are entropy fluxes $q^k$ such that
	\begin{equation*}
		\DD q^k(\bu)=\DD\eta(\bu)\DD\bff^k(\bu),\qquad k=1,\ldots,d,
	\end{equation*}
	and that $\DD^2\eta>0$.

	\subsection{Multi-dimensional mesh and discrete space}
	We extend the one-dimensional notation to the multi-dimensional case
	using tensor products.
	Identify
	\[
	\mathbb T^d
	=(\mathbb R/\mathbb Z)^d
	=\prod_{k=1}^d\bigl([0,1]/\{0,1\}\bigr).
	\]
	Given $N\in\mathbb N$, let
	$h=N^{-1}$ and let
	$\boldsymbol j=(j_1,\ldots,j_d)\in\mathbb Z_N^d$, with all components
	understood modulo $N$.  Let $\boldsymbol\xi_k$ denote the $k$-th
	Cartesian coordinate vector and set $x_{j_k}=j_kh$. We define the cells by
	\begin{equation*}
		K_{\boldsymbol j}
		:=\prod_{k=1}^d
		\bigl(x_{j_k-\frac12},x_{j_k+\frac12}\bigr),
		\qquad
		\mathcal T_h:=\{K_{\boldsymbol j}:\boldsymbol j\in\mathbb Z_N^d\}.
	\end{equation*}
	The cells cover $\mathbb T^d$ up to their interfaces and satisfy
	\[
	|K_{\boldsymbol j}|=h^d,
	\qquad
	\operatorname{diam}(K_{\boldsymbol j})=\sqrt d\,h.
	\]
	
	For a cell $K\in\mathcal T_h$, let $\mathcal E_K$ denote the set of
	its $(d-1)$-dimensional faces.  If neighboring cells $K,L$
	share a face, we write
	\[
	\sigma=K|L=\partial K\cap\partial L.
	\]
	The unit normal to $\sigma$ pointing outward from $K$ is denoted by
	$\bn_{\sigma,K}$; hence
	$\bn_{\sigma,L}=-\bn_{\sigma,K}$.  More explicitly, the face orthogonal
	to $\boldsymbol\xi_k$ between $K_{\boldsymbol j}$ and its neighbor in
	the positive $k$-th coordinate direction is
	\begin{equation*}
		\sigma_{\boldsymbol j+\frac12\boldsymbol\xi_k}
		:=K_{\boldsymbol j}|K_{\boldsymbol j+\boldsymbol\xi_k},
		\qquad
		\bn_{\sigma_{\boldsymbol j+\frac12\boldsymbol\xi_k},K_{\boldsymbol j}}
		=\boldsymbol\xi_k,
		\qquad
		|\sigma_{\boldsymbol j+\frac12\boldsymbol\xi_k}|=h^{d-1}.
	\end{equation*}
	The distance between the centers of the two cells adjacent to any face
	is $h$, and therefore
	\begin{equation*}
		|K_{\boldsymbol j}|
		=h|\sigma_{\boldsymbol j+\frac12\boldsymbol\xi_k}|.
	\end{equation*}
	For $\bw_h\in[Q_h]^m$, we define the forward discrete gradient by
	\begin{equation*}
		(\nabla_h\bw_h)|_{K_{\boldsymbol j}}
		:=\left(\frac{\bw_{\boldsymbol j+\boldsymbol\xi_k}
			-\bw_{\boldsymbol j}}{h}\right)_{k=1}^d,
		\qquad \boldsymbol j\in\mathbb Z_N^d.
	\end{equation*}
	
	\subsection{Finite volume method}
	
	For each direction $k$, we choose the numerical viscosity matrix
	\begin{equation}\label{eq:matrix-viscosity-regularity-multi}
		\bD^k\in C^{0,1}_{\mathrm{loc}}
		(\mathcal G\times\mathcal G;\mathbb R^{m\times m}),
		\qquad k=1,\ldots,d.
	\end{equation}
	Then the numerical flux is defined by
	\begin{equation}\label{eq:matrix-flux-multi}
		\widehat{\bff}^{\,k}(\ba,\bb)
		:=\frac{\bff^k(\ba)+\bff^k(\bb)}2
		-\bD^k(\ba,\bb)(\bb-\ba),
		\qquad k=1,\ldots,d.
	\end{equation}
	The multi-dimensional semi-discrete finite volume method reads
	\begin{equation}\label{eq:fv-multi}
		\frac{\mathrm d\bu_{h,\boldsymbol j}}{\mathrm dt}
		+\sum_{k=1}^d
		\frac{\widehat{\bff}^{\,k}
			(\bu_{h,\boldsymbol j},\bu_{h,\boldsymbol j+\boldsymbol\xi_k})
			-\widehat{\bff}^{\,k}
			(\bu_{h,\boldsymbol j-\boldsymbol\xi_k},\bu_{h,\boldsymbol j})}{h}
		=0,
		\qquad \boldsymbol j\in\mathbb Z_N^d,
	\end{equation}
	with the cell-average initialization
	\begin{equation}\label{eq:cell-average-initialization-multi}
		\bu_h^0:=\Pi_h\bu_0,
		\qquad
		\bu_{h,\boldsymbol j}(0)=\frac1{|K_{\boldsymbol j}|}
		\int_{K_{\boldsymbol j}}\bu_0(x)\,\mathrm dx.
	\end{equation}
	We define the entropy potential and numerical
	entropy dissipation by
	\begin{align*}
		\psi^k(\ba)&:=\DD\eta(\ba)\cdot\bff^k(\ba)-q^k(\ba),\\
		\mathcal P^k(\ba,\bb)
		&:=\psi^k(\bb)-\psi^k(\ba)
		-\bigl(\DD\eta(\bb)-\DD\eta(\ba)\bigr)
		\cdot\widehat{\bff}^{\,k}(\ba,\bb).
	\end{align*}
	
	\begin{Assumption}[\textbf{Uniform boundedness of the numerical solution}]
		\label{ass:numerical-range-multi}
		There is a compact convex set $\mathcal{K}\Subset\mathcal G$, independent
		of $h$, such that the numerical solution is defined on $[0,T]$ and
		\begin{equation*}
			\bu_{h,\boldsymbol j}(t)\in\mathcal{K},
			\qquad
			\boldsymbol j\in\mathbb Z_N^d,\quad 0\leq t\leq T.
		\end{equation*}
	\end{Assumption}
	
	\subsection{Optimal-order error estimates in the multi-dimensional case}
	
	\begin{thrm}[\textbf{Optimal-order error estimate in the multi-dimensional case}]
		\label{thm:multi}
		Let $\bu_0\in H^s(\mathbb T^d;\mathbb R^m)$ for an integer
		$s>d/2+3$, and let $\bu^{\mathrm{ex}}$ be the corresponding strong
		solution of \eqref{eq:system-multi} on $[0,T]$, where $0<T<T_*$.  Let
		$\bu_{h,\boldsymbol j}$ be a solution of the numerical scheme \eqref{eq:fv-multi}, and suppose that
		Assumption~\ref{ass:numerical-range-multi} holds with a compact convex
		set $\mathcal{K}\Subset\mathcal G$.
		Let $\mathcal{K}^{\mathrm{ex}},\mathcal{K}_{*}\Subset\mathcal G$ be
		compact convex sets satisfying
		\begin{align*}
			&\bu^{\mathrm{ex}}(t,x)\in\mathcal{K}^{\mathrm{ex}},
			\qquad (t,x)\in[0,T]\times\mathbb T^d,
			\\
			&\mathcal{K}\subset\operatorname{int}\mathcal{K}_{*}, \qquad \mathcal{K}^{\mathrm{ex}}
			\subset\operatorname{int}\mathcal{K}_{*}.
		\end{align*}
		Suppose that each directional numerical flux satisfies
		Assumption~\ref{ass:entropy-stability} on $\mathcal{K}_{*}$.
		Then there exist $h_0>0$ and $C>0$, independent of $h$, such that,
		whenever $0<h\leq h_0$,
		\begin{equation}\label{eq:optimal-multi}
			\sup_{0\leq t\leq T}
			\|\bu_h(t)-\bu^{\mathrm{ex}}(t)\|_{L^2(\mathbb T^d)}
			\leq Ch.
		\end{equation}
		The constant may depend on the supremum and Lipschitz bounds of the
		matrices $\bD^k$ on $\mathcal{K}_{*}\times\mathcal{K}_{*}$.
	\end{thrm}
	
	\noindent The proof of Theorem~\ref{thm:multi} is given in
	Appendix~\ref{app:multidimensional-error-estimate}.
	Following the one-dimensional argument in
	Section~\ref{sec:coercive-error-estimates}, we obtain the following
	discrete gradient error estimate under Assumption~\ref{ass:entropy-production-coercivity}.
	
	\begin{crllr}[\textbf{Error estimates for the discrete gradient in the multi-dimensional case}]
		\label{cor:multi-coercive-error-jumps}
		Under the assumptions of Theorem~\ref{thm:multi}, suppose in addition
		that each directional numerical flux satisfies
		Assumption~\ref{ass:entropy-production-coercivity} on $\mathcal{K}_{*}$
		with a common coercivity constant $C_{\mathrm{coe}}>0$.
		Then, for sufficiently small $h$, there is a constant $C>0$,
		independent of $h$, such that
		\begin{equation*}
			\|\nabla_h\bu_h-\nabla_x\bu^{\mathrm{ex}}\|_{L^2(0,T;L^2(\mathbb T^d))}
			\leq Ch^{1/2}.
		\end{equation*}
		The constant $C$ may depend on $C_{\mathrm{coe}}^{-1}$.
	\end{crllr}

	\begin{rmrk}[\textbf{Fully discrete approximation and optimal order estimates}]\label{rem:order}
		\phantom{x}
		\begin{itemize}
			\item The above results transfer directly to a fully discrete scheme based on implicit Euler. Indeed, the only additional difficulty is controlling temporal jumps in the relative entropy remainders, which is already addressed in an abstract setting in Egger et al. \cite[Lemma 15]{Egger2022}.
			\item From a purely approximation-theoretic point of view, the convergence rate for the discrete gradients is suboptimal; errors of order $h$ are possible. However, the hyperbolic problem provides no intrinsic gradient control, and these estimates arise from numerical diffusion. Hence, it seems impossible to obtain the optimal gradient order from a purely relative entropy approach.
		\end{itemize}       
	\end{rmrk}
	
	\section{Application to the multi-dimensional Euler system}
	\label{sec:euler-application}
	
	In this section, we apply the preceding framework to the multi-dimensional
	compressible Euler system of gas dynamics.  
	The physical entropy generates the convex
	mathematical entropy for the Euler equations.  Hence, under the uniform
	boundedness assumption and the entropy stability condition
	stated above, Theorem~\ref{thm:multi} yields the
	optimal $O(h)$ error estimate.  Our main purpose here, however, is to
	reformulate the preceding stability argument in terms of relative
	energy, which is the natural quantity in the analysis of compressible
	flows. 
	In this section we use notation commonly used in the literature for the Euler system.
	
	The complete Euler system describes the motion of a compressible gas.  Let
	$\varrho>0$ be the mass density, $\bm u\in\mathbb R^d$ the fluid
	velocity, $\bm m:=\varrho\bm u$ the momentum density,
	$\vartheta>0$ the absolute temperature, $p$ the pressure, $e$ the
	specific internal energy, and $s$ the specific entropy.  The total
	energy is
	\begin{equation*}
		E
		:=\frac{|\bm m|^2}{2\varrho}+\varrho e.
	\end{equation*}
	The
	multi-dimensional Euler system reads
	\begin{align*}
		\partial_t\varrho+\operatorname{div}_x\bm m&=0,
		\\
		\partial_t\bm m
		+\operatorname{div}_x\left(\frac{\bm m\otimes\bm m}{\varrho}\right)
		+\nabla_xp&=0,
		\\
		\partial_tE
		+\operatorname{div}_x\left[
		(E+p)\frac{\bm m}{\varrho}
		\right]&=0.
	\end{align*}
	The three equations express conservation of mass, momentum, and total
	energy, respectively.  They are closed by constitutive relations for
	$p=p(\varrho,\vartheta)$ and $e=e(\varrho,\vartheta)$.  We consider a
	calorically perfect gas and normalize the gas constant to one, so that
	\begin{equation}\label{eq:perfect-gas-law}
		p=\varrho\vartheta=(\gamma-1)\varrho e,
		\qquad
		e=c_v\vartheta,
		\qquad
		c_v=\frac1{\gamma-1},
		\qquad \gamma>1.
	\end{equation}
	The specific entropy is
	\begin{equation}\label{eq:perfect-gas-specific-entropy}
		s(\varrho,\vartheta)
		=c_v\log\vartheta-\log\varrho.
	\end{equation}
	These relations satisfy Gibbs' equation
	\begin{equation*}
		\vartheta\,\mathrm ds
		=\mathrm de+p\,\mathrm d\left(\frac1\varrho\right).
	\end{equation*}
	The physical state space of the conservative variables is
	\begin{equation*}
		\mathcal G
		:=\left\{(\varrho,\bm m,E):
		\varrho>0,\quad
		E-\frac{|\bm m|^2}{2\varrho}>0\right\}.
	\end{equation*}
	For
	$[\varrho,\bm m,E]\in\mathcal G$, the primitive and
	thermodynamic variables are recovered by
	\begin{equation}\label{eq:euler-standard-recovery}
		\bm u:=\frac{\bm m}{\varrho},
		\qquad
		e:=\frac1\varrho
		\left(E-\frac{|\bm m|^2}{2\varrho}\right),
		\qquad
		\vartheta:=\frac e{c_v},
	\end{equation}
	and the pressure $p$ and total entropy $S$ are given by
	\begin{equation*}
		p(\varrho,\bm m,E):=(\gamma-1)
		\left(E-\frac{|\bm m|^2}{2\varrho}\right),
		\qquad
		S(\varrho,\bm m,E):=\varrho s(\varrho,\vartheta).
	\end{equation*}
	Equivalently, the Euler system has the vector form
	\begin{equation}\label{eq:euler-standard-vector-form}
		\partial_t U
		+\sum_{k=1}^d\partial_{x_k}
		F^k(U)=0,
	\end{equation}
	where $U=(\varrho,\bm m,E)^{\mathsf T}$ denotes the conservative state
	and the fluxes are given by
	\begin{equation*}
		F^k(U)
		:=\left(
		m_k,\;
		\frac{m_k\bm m}{\varrho}
		+p(\varrho,\bm m,E)\boldsymbol\xi_k,\;
		\bigl(E+p(\varrho,\bm m,E)\bigr)
		\frac{m_k}{\varrho}
		\right)^{\mathsf T}.
	\end{equation*}
	Since $\varrho>0$ on $\mathcal G$, we have
	$F^k\in C^\infty(\mathcal G;\mathbb R^{d+2})$, and in particular
	$F^k\in C^4(\mathcal G;\mathbb R^{d+2})$.
	
	For these conservative variables, the convex mathematical entropy and
	its entropy flux are
	\begin{equation*}
		\eta(\varrho,\bm m,E):=-S(\varrho,\bm m,E),
		\qquad
		q^k(\varrho,\bm m,E)
		:=-S(\varrho,\bm m,E)\frac{m_k}{\varrho}.
	\end{equation*}
	The corresponding entropy variable and entropy potential are
	\begin{align*}
		\bz(\varrho,\bm m,E)
		&:=\DD_{(\varrho,\bm m,E)}
		\eta(\varrho,\bm m,E)
		=\left(
		\frac1\vartheta\left(e+\frac p\varrho
		-\frac{|\bm u|^2}{2}\right)-s,\;
		\frac{\bm u}{\vartheta},\;
		-\frac1\vartheta
		\right)^{\mathsf T},                                     \\
		\psi^k(\varrho,\bm m,E)
		&:=\bz(\varrho,\bm m,E)\cdot F^k(\varrho,\bm m,E)
		-q^k(\varrho,\bm m,E)
		=m_k.
	\end{align*}
	
	We now define the relative entropy.  For two states
	$[\varrho,\bm m,E]$ and
	$[\widetilde\varrho,\widetilde{\bm m},\widetilde E]$ in
	$\mathcal G$, let
	$[\bm u,\vartheta,s]$ and
	$[\widetilde{\bm u},\widetilde\vartheta,\widetilde s]$ denote the
	associated velocity, temperature, and specific entropy recovered
	through \eqref{eq:euler-standard-recovery} and
	\eqref{eq:perfect-gas-specific-entropy}.  
	The relative entropy for the Euler system reads
	\begin{align}
		\eta
		(\varrho,\bm m,E
		\mid\widetilde\varrho,\widetilde{\bm m},\widetilde E)
		&:=
		\eta(\varrho,\bm m,E)
		-\eta
		(\widetilde\varrho,\widetilde{\bm m},\widetilde E)
		-\bz(\widetilde\varrho,\widetilde{\bm m},\widetilde E)
		\cdot
		\begin{pmatrix}
			\varrho-\widetilde\varrho\\
			\bm m-\widetilde{\bm m}\\
			E-\widetilde E
		\end{pmatrix}
		\notag\\
		&=
		\frac{\varrho}{2\widetilde\vartheta}
		|\bm u-\widetilde{\bm u}|^2+
		\frac{c_v\varrho}{\widetilde\vartheta}
		(\vartheta-\widetilde\vartheta)
		-\varrho(s-\widetilde s)
		-(\varrho-\widetilde\varrho).
		\label{eq:euler-relative-entropy}
	\end{align}
	
	We use the numerical scheme \eqref{eq:fv-multi} and initialization
	\eqref{eq:cell-average-initialization-multi} with $\bu_h=U_h$ and
	$\bff^k=F^k$.  The numerical fluxes \eqref{eq:matrix-flux-multi}
	are denoted by $\widehat{F}^{\,k}$, with viscosity matrices satisfying
	\eqref{eq:matrix-viscosity-regularity-multi}.
	The error estimates established in Section~\ref{sec:multidimensional}
	apply directly to the Euler system with the relative entropy
	\eqref{eq:euler-relative-entropy}, leading to the following result.
	
	\begin{crllr}[\textbf{Optimal-order error estimates for the Euler system}]
		\label{thm:euler-optimal}
		Let $U_0\in H^s(\mathbb T^d;\mathbb R^{d+2})$ for an integer
		$s>d/2+3$, with values compactly contained in $\mathcal G$, and let
		$U^{\mathrm{ex}}$ be the corresponding strong solution of
		\eqref{eq:euler-standard-vector-form} on $[0,T]$, where $0<T<T_*$.  Let
		$U_{h,\boldsymbol j}$ solve \eqref{eq:fv-multi}, and suppose that
		Assumption~\ref{ass:euler-numerical-range} stated below holds.  Let
		$\mathcal{K}_{*}\Subset\mathcal G$ be a compact convex set whose interior
		contains $\mathcal{K}$ and the range of $U^{\mathrm{ex}}$.  Suppose that
		each directional numerical flux satisfies
		Assumption~\ref{ass:entropy-stability} on $\mathcal{K}_{*}$.  Then there exist
		$h_0>0$ and $C>0$, independent of $h$, such that, whenever
		$0<h\leq h_0$,
		\begin{equation*}
			\sup_{0\leq t\leq T}
			\|U_h(t)-U^{\mathrm{ex}}(t)\|_{L^2(\mathbb T^d)}
			\leq Ch.
		\end{equation*}
	\end{crllr}
	
	Relative energy combines a relative kinetic energy term with a
	thermodynamic contribution and is widely used in the stability and error
	analysis of compressible flows; see
	\cite{FeireislEtAl2021,lukavcova2022error}.
	We therefore derive a discrete relative energy inequality to connect
	the preceding general estimates with this framework.
	
	\subsection{Relative energy}
	For a conservative state $U\in\mathcal G$,
	we introduce the conservative--entropy variables
	$(\varrho,\bm m,S)^{\mathsf T}$, where
	$S=\varrho s(\varrho,\vartheta)$ is the total entropy.
	Eliminating $\vartheta$ from \eqref{eq:perfect-gas-law} and
	\eqref{eq:perfect-gas-specific-entropy} yields
	$p(\varrho,S):=\varrho^\gamma
	\exp\bigl(S/(c_v\varrho)\bigr)$,
	$\varrho e(\varrho,S)=c_vp(\varrho,S)$, and
	$\vartheta(\varrho,S)=p(\varrho,S)/\varrho$.
	The total energy expressed in the conservative--entropy variables is
	\[
	E(\varrho,\bm m,S):=|\bm m|^2/(2\varrho)+\varrho e(\varrho,S).
	\]
	The corresponding admissible state space is
	$\mathcal G_{S}:=\{(\varrho,\bm m,S)\in\mathbb R^{d+2}:\varrho>0\}$.
	The gradient of $E(\varrho,\bm m,S)$ is
	\begin{equation}\label{eq:euler-total-energy-gradient}
		\DD_{(\varrho,\bm m,S)}E(\varrho,\bm m,S)
		=\left(
		-\frac{|\bm m|^2}{2\varrho^2}
		+p(\varrho,S)
		\left(\frac{c_v\gamma}{\varrho}
		-\frac{S}{\varrho^2}\right),\;
		\frac{\bm m}{\varrho},\;
		\frac{p(\varrho,S)}{\varrho}
		\right)^{\mathsf T}.
	\end{equation}
	The total energy $E$ is strictly convex with respect to the conservative--entropy variables; see
	\cite{FeireislEtAl2021}.
	
	For
	$[\varrho,\bm m,S],
	[\widetilde\varrho,\widetilde{\bm m},\widetilde S]
	\in\mathcal G_{S}$, set
	$\widetilde{\bm u}:=\widetilde{\bm m}/\widetilde\varrho$ and
	$\widetilde\vartheta:=p(\widetilde\varrho,\widetilde S)/\widetilde\varrho$.
	The Bregman distance associated with $E$ defines the relative energy:
	\[
	E(\varrho,\bm m,S
	\mid\widetilde\varrho,\widetilde{\bm u},\widetilde\vartheta)
	:=
	E(\varrho,\bm m,S)
	-E(\widetilde\varrho,\widetilde{\bm m},\widetilde S)
	-\DD E(\widetilde\varrho,\widetilde{\bm m},\widetilde S)
	\cdot
	\begin{pmatrix}
		\varrho-\widetilde\varrho\\
		\bm m-\widetilde{\bm m}\\
		S-\widetilde S
	\end{pmatrix}.
	\]
	Using \eqref{eq:euler-total-energy-gradient}, this Bregman distance
	takes the following explicit form:
	\begin{align}
		E(\varrho,\bm m,S
		\mid\widetilde\varrho,\widetilde{\bm u},\widetilde\vartheta)
		&=
		\frac{\varrho}{2}
		\left|\frac{\bm m}{\varrho}-\widetilde{\bm u}\right|^2
		+\varrho e(\varrho,S)
		-\frac{\partial
			\bigl(\widetilde\varrho
			e(\widetilde\varrho,\widetilde S)\bigr)}
		{\partial\widetilde\varrho}
		(\varrho-\widetilde\varrho)
		-\frac{\partial
			\bigl(\widetilde\varrho
			e(\widetilde\varrho,\widetilde S)\bigr)}
		{\partial\widetilde S}
		(S-\widetilde S)
		-\widetilde\varrho e(\widetilde\varrho,\widetilde S)
		\notag\\
		&=
		\frac{\varrho}{2}
		\left|\frac{\bm m}{\varrho}-\widetilde{\bm u}\right|^2
		+\varrho e(\varrho,S)
		-\widetilde\varrho e(\widetilde\varrho,\widetilde S)
		-p(\widetilde\varrho,\widetilde S)
		\left(
		\frac{c_v\gamma}{\widetilde\varrho}
		-\frac{\widetilde S}{\widetilde\varrho^2}
		\right)
		(\varrho-\widetilde\varrho)
		-\frac{p(\widetilde\varrho,\widetilde S)}
		{\widetilde\varrho}
		(S-\widetilde S).
		\label{eq:euler-relative-energy}
	\end{align}
	The argument of
	\cite[Lemma~2.7]{lukavcova2022error} establishes, on every compact convex set
	$\mathcal{K}_{S}\Subset\mathcal G_{S}$, the equivalence
	\begin{equation*}
		E(\varrho,\bm m,S
		\mid\widetilde\varrho,\widetilde{\bm u},\widetilde\vartheta)
		\approx
		|\bm m-\widetilde{\bm m}|^2
		+|S-\widetilde S|^2
		+|\varrho-\widetilde\varrho|^2,
		\qquad
		[\varrho,\bm m,S],
		[\widetilde\varrho,\widetilde{\bm m},\widetilde S]
		\in\mathcal{K}_{S}.
	\end{equation*}
	
	The relative entropy and relative energy are related by a simple
	identity.  Multiplying
	\eqref{eq:euler-relative-entropy} by the temperature of the comparison
	state, we obtain
	\begin{align*}
		&\widetilde\vartheta\,
		\eta(\varrho,\boldsymbol m,E
		\mid\widetilde\varrho,\widetilde{\boldsymbol m},\widetilde E)
		\notag\\
		&\quad=
		\frac{\varrho}{2}
		|\boldsymbol u-\widetilde{\boldsymbol u}|^2
		+c_v\varrho(\vartheta-\widetilde\vartheta)
		-\widetilde\vartheta\varrho(s-\widetilde s)
		-\widetilde\vartheta(\varrho-\widetilde\varrho)
		\notag\\
		&\quad=
		\frac{\varrho}{2}
		|\boldsymbol u-\widetilde{\boldsymbol u}|^2
		+c_v\varrho\vartheta
		-c_v\widetilde\varrho\widetilde\vartheta
		-\widetilde\vartheta(c_v+1-\widetilde s)
		(\varrho-\widetilde\varrho)
		-\widetilde\vartheta
		(\varrho s-\widetilde\varrho\widetilde s)
		\notag\\
		&\quad=
		\frac{\varrho}{2}
		|\boldsymbol u-\widetilde{\boldsymbol u}|^2
		+\varrho e-\widetilde\varrho\widetilde e
		-\widetilde p
		\left(
		\frac{c_v\gamma}{\widetilde\varrho}
		-\frac{\widetilde S}{\widetilde\varrho^2}
		\right)(\varrho-\widetilde\varrho)
		-\frac{\widetilde p}{\widetilde\varrho}
		(S-\widetilde S)
		\notag\\
		&\quad=
		E(\varrho,\boldsymbol m,S
		\mid\widetilde\varrho,\widetilde{\boldsymbol u},
		\widetilde\vartheta).
	\end{align*}
	Here we used $S=\varrho s$,
	$\widetilde S=\widetilde\varrho\widetilde s$,
	$e=c_v\vartheta$,
	$\widetilde p/\widetilde\varrho=\widetilde\vartheta$, and
	$c_v\gamma=c_v+1$.
	
	\begin{Assumption}[\textbf{Uniform boundedness}]
		\label{ass:euler-numerical-range}
		There are constants $\underline\varrho>0$, $\overline E>0$, and
		$\underline s\in\mathbb R$, independent of $h$, such that the numerical
		solution $U_h$ is defined on $[0,T]$, takes values in
		$\mathcal G$, and satisfies
		\begin{equation*}
			\varrho_h\geq\underline\varrho,
			\qquad E_h\leq\overline E,
			\qquad
			s(\varrho_h,\vartheta_h)\geq\underline s,
		\end{equation*}
		for every $t\in[0,T]$ and almost every $x\in\mathbb T^d$.
		Here $\vartheta_h$ is the temperature of
		$U_h$.
	\end{Assumption}
	
	Following the argument in \cite[Lemma~3]{feireisl2020convergence},
	Assumption~\ref{ass:euler-numerical-range} implies that $U_h$ takes
	values in the compact convex set
	\begin{equation*}
		\mathcal{K}
		:=\left\{(\varrho,\bm m,E)\in\mathbb R^{d+2}:
		\underline\varrho\leq\varrho\leq\overline\varrho,\quad
		|\bm m|\leq\overline{\bm m},\quad E\leq\overline E,\quad
		E-\frac{|\bm m|^2}{2\varrho}\geq\underline{\mathcal I}
		\right\}\Subset\mathcal G,
	\end{equation*}
	for some constants $\overline\varrho>\underline\varrho$,
	$\overline{\bm m}>0$, and $\underline{\mathcal I}>0$, independent of $h$.

	\subsection{Relative energy inequality}
	
	We now adapt the preceding relative entropy argument to the relative
	energy.
	
	\begin{thrm}[\textbf{Error estimates in relative energy for the Euler system}]
		\label{thm:euler-relative-energy-inequality}
		Under the assumptions of Corollary~\ref{thm:euler-optimal}, let us define
		the cell averages and the associated velocity and temperature of the exact solution by
		\begin{equation}\label{eq:euler-exact-cell-average}
			\begin{gathered}
				\widetilde{U}_{\boldsymbol j}(t)
				:=(\Pi_hU^{\mathrm{ex}}(t))|_{K_{\boldsymbol j}},
				\qquad
				\widetilde{U}_{\boldsymbol j}
				=(\widetilde\varrho_{\boldsymbol j},
				\widetilde{\bm m}_{\boldsymbol j},
				\widetilde E_{\boldsymbol j})^{\mathsf T},
				\\
				\widetilde{\bm u}_{\boldsymbol j}
				:=\frac{\widetilde{\bm m}_{\boldsymbol j}}
				{\widetilde\varrho_{\boldsymbol j}},
				\qquad
				\widetilde\vartheta_{\boldsymbol j}(t)
				:=\frac{\gamma-1}{\widetilde\varrho_{\boldsymbol j}}
				\left(
				\widetilde E_{\boldsymbol j}
				-\frac{|\widetilde{\bm m}_{\boldsymbol j}|^2}
				{2\widetilde\varrho_{\boldsymbol j}}
				\right).
			\end{gathered}
		\end{equation}
		Set $\be_{\boldsymbol j}:=U_{h,\boldsymbol j}
		-\widetilde{U}_{\boldsymbol j}$ and
		$S_{h,\boldsymbol j}:=S(U_{h,\boldsymbol j})$.
		We define the discrete relative energy by
		\begin{equation}\label{eq:euler-discrete-relative-energy}
			\mathcal E_h(t)
			:=h^d\sum_{\boldsymbol j}
			E(
			\varrho_{h,\boldsymbol j},\bm m_{h,\boldsymbol j},
			S_{h,\boldsymbol j}
			\mid
			\widetilde\varrho_{\boldsymbol j},
			\widetilde{\bm u}_{\boldsymbol j},
			\widetilde\vartheta_{\boldsymbol j}).
		\end{equation}
		Then there exist $h_0>0$ and $C>0$, independent of $h$, such that,
		whenever $0<h\leq h_0$, $\mathcal E_h$ satisfies
		\begin{align}
			\frac{\mathrm d}{\mathrm dt}\mathcal E_h
			&+h^{d-1}\sum_{\boldsymbol j}\sum_{k=1}^d
			\avs{\widetilde\vartheta}_{
				\boldsymbol j+\frac12\boldsymbol\xi_k}
			\mathcal P^k(U_{h,\boldsymbol j},
			\widetilde U_{\boldsymbol j}
			+\be_{\boldsymbol j+\boldsymbol\xi_k})
			\leq C\mathcal E_h
			+Ch^2.
			\label{eq:euler-relative-energy-evolution}
		\end{align}
	\end{thrm}
	
	\noindent The proof of Theorem~\ref{thm:euler-relative-energy-inequality} is given in Appendix~\ref{app:euler-relative-energy-inequality}.
	
	Dropping the nonnegative dissipation
	terms in the relative energy inequality
	\eqref{eq:euler-relative-energy-evolution}
	and applying Gronwall's inequality give
	\begin{equation*}
		\sup_{0\leq t\leq T}\mathcal E_h(t)
		\leq Ch^2.
	\end{equation*}
	Thus Theorem~\ref{thm:euler-relative-energy-inequality} also implies Corollary~\ref{thm:euler-optimal}.
	
	\section{Numerical tests}
	\label{sec:numerical-test}
	
	In this section, we present two numerical experiments for the two-dimensional
	Euler system with smooth exact solutions.  We examine the convergence
	rates of the numerical solution, its discrete gradient, the relative
	entropy, and the relative energy.
	
	We set $\gamma=1.4$, use periodic boundary conditions on
	$\Omega=(x_L,x_R)^2$, and use a uniform $N\times N$ mesh
	with $h=(x_R-x_L)/N$.  We apply the finite volume scheme~\eqref{eq:fv-multi}
	with the local Lax--Friedrichs flux~\eqref{eq:matrix-flux-multi}, choosing
	\begin{equation*}
		\bD^k(U_L,U_R)=\frac{a^k_{LR}}2\bI,\qquad
		a^k_{LR}=\max\{|u_{L,k}|+c_L,\ |u_{R,k}|+c_R\},\qquad
		c=\sqrt{\gamma p/\varrho},\quad k=1,2.
	\end{equation*}
	We advance the solution in time by the forward Euler method with a CFL
	number of $0.45$.
	
	For each cell $K_{\boldsymbol j}$, let
	$U_{h,\boldsymbol j}=(\varrho_{h,\boldsymbol j},
	\bm m_{h,\boldsymbol j},E_{h,\boldsymbol j})^{\mathsf T}$ be the numerical
	solution and
	$\widetilde U_{\boldsymbol j}=(\widetilde\varrho_{\boldsymbol j},
	\widetilde{\bm m}_{\boldsymbol j},\widetilde E_{\boldsymbol j})^{\mathsf T}$
	be the cell-average projection of the exact solution.
	We denote the entropy evaluated at these states, as in
	Section~\ref{sec:euler-application}, by
	$S_{h,\boldsymbol j}$ and $\widetilde S_{\boldsymbol j}$,
	respectively.
	
	At the final time $T$, we measure the $L^2$ errors in density, total
	energy, and total entropy by
	\begin{equation*}
		e_\varrho:=\left(h^2\sum_{\boldsymbol j}
		|\varrho_{h,\boldsymbol j}-\widetilde\varrho_{\boldsymbol j}|^2\right)^{1/2},\quad
		e_E:=\left(h^2\sum_{\boldsymbol j}
		|E_{h,\boldsymbol j}-\widetilde E_{\boldsymbol j}|^2\right)^{1/2},\quad
		e_S:=\left(h^2\sum_{\boldsymbol j}
		|S_{h,\boldsymbol j}-\widetilde S_{\boldsymbol j}|^2\right)^{1/2}.
	\end{equation*}
	The discrete relative entropy and relative energy are defined using
	\eqref{eq:euler-relative-entropy} and \eqref{eq:euler-relative-energy} by
	\begin{equation*}
		\mathcal H_h:=h^2\sum_{\boldsymbol j}
		\eta\bigl(U_{h,\boldsymbol j}\mid\widetilde U_{\boldsymbol j}\bigr),\quad
		\mathcal E_h:=h^2\sum_{\boldsymbol j}
		E\bigl(\varrho_{h,\boldsymbol j},\bm m_{h,\boldsymbol j},S_{h,\boldsymbol j}
		\mid\widetilde\varrho_{\boldsymbol j},\widetilde{\bm u}_{\boldsymbol j},
		\widetilde\vartheta_{\boldsymbol j}\bigr).
	\end{equation*}
	We measure the discrete gradient error in the $L^2(0,T;L^2(\Omega))$
	norm by
	\begin{equation*}
		e_\nabla:=\left(\int_0^T\sum_{\boldsymbol j}\int_{K_{\boldsymbol j}}
		\left\| \nabla_hU_h(t,x)-\nabla_x U^{\mathrm{ex}}(t,x)\right\| ^2
		\,\mathrm dx\,\mathrm dt\right)^{1/2},
	\end{equation*}
	where $\nabla_h$ is the discrete gradient operator defined in
	Section~\ref{sec:multidimensional}.

	\subsection{Periodic density wave problem}
	
	We first consider the periodic density wave problem
	from~\cite{chu2026comparative}.
	We take $x_L=-1$ and $x_R=1$.  For $x=(x_1,x_2)$, the exact
	solution is
	\begin{equation*}
		\varrho^{\mathrm{ex}}(t,x)
		=1+\frac15\sin \bigl(\pi(x_1+x_2-0.3t)\bigr),\qquad
		\bm u^{\mathrm{ex}}=(1,-0.7),\qquad p^{\mathrm{ex}}=1.
	\end{equation*}
	The corresponding cell averages on a cell centered at
	$(x_{1,i},x_{2,j})$ are
	\begin{equation*}
		\begin{aligned}
			\widetilde\varrho_{i,j}(t)
			&=1+\frac15\left(\frac{\sin(\pi h/2)}{\pi h/2}\right)^2
			\sin \bigl(\pi(x_{1,i}+x_{2,j}-0.3t)\bigr),
			\\
			\widetilde U_{i,j}(t)
			&=\left(\widetilde\varrho_{i,j},\widetilde\varrho_{i,j},
			-0.7\widetilde\varrho_{i,j},
			\frac1{\gamma-1}+0.745\widetilde\varrho_{i,j}\right)^{\mathsf T}.
		\end{aligned}
	\end{equation*}
	
\begin{figure}[htbp]
		\centering
		\includegraphics[width=0.465\linewidth]{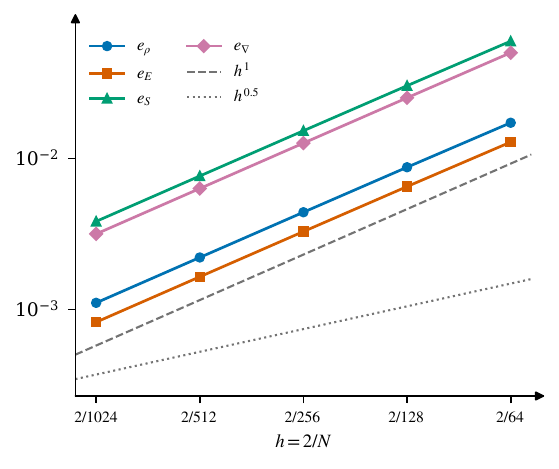}%
		\hspace{0.02\linewidth}%
		\includegraphics[width=0.465\linewidth]{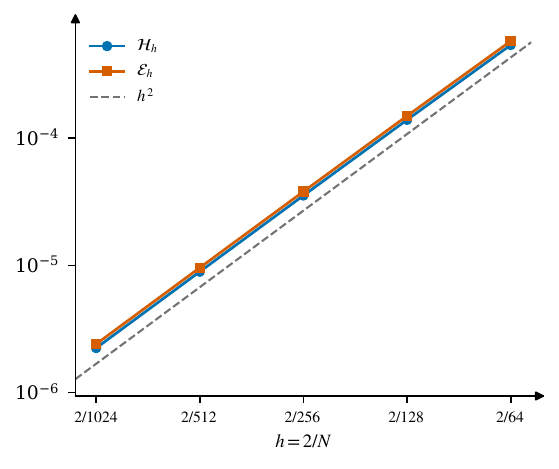}
		\caption{Convergence for the periodic density wave problem at $T=0.1$.
			Left: final-time $L^2$ errors in density, total energy,
			and total entropy, together with the space--time
			discrete gradient error $e_\nabla$; dashed and dotted lines
			indicate $h$ and $h^{1/2}$, respectively.
			Right: relative entropy $\mathcal H_h$ and relative energy
			$\mathcal E_h$; the dashed line indicates $h^2$.}
		\label{fig:density-wave-convergence}
	\end{figure}

	We perform computations on uniform $N\times N$ meshes with
	$N=64,128,256,512,1024$ and $h=2/N$ up to the final time $T=0.1$.
	Table~\ref{tab:density-wave-T01} and
	Figure~\ref{fig:density-wave-convergence} report the final-time errors
	in density, total energy, and total entropy, together
	with the relative entropy, relative energy, and space--time
	discrete gradient error.
	
	The solution errors converge at first order, while the relative entropy
	and relative energy converge at second order, in agreement with the
	theoretical convergence rates.
	The discrete gradient error also converges at first order,
	exceeding the half-order rate established in
	Corollary~\ref{cor:multi-coercive-error-jumps}.
	This suggests that the estimate for the discrete gradient may not be
	sharp for smooth solutions, as discussed in Remark~\ref{rem:order}.
	
	\begin{table}[htbp]
		\centering
		\small
		\caption{Periodic density wave problem at $T=0.1$: errors and convergence orders.
			Top: solution errors; bottom: relative entropy, relative energy,
			and space--time discrete gradient error.}
		\label{tab:density-wave-T01}
		\setlength{\tabcolsep}{5pt}
		\begin{tabular}{r rr rr rr}
			\toprule
			$N$ & $e_\varrho$ & Order & $e_E$ & Order & $e_S$ & Order\\
			\midrule
			64 & $1.7240\!\times\!10^{-2}$ & --- & $1.2844\!\times\!10^{-2}$ & --- & $5.9767\!\times\!10^{-2}$ & ---\\
			128 & $8.7517\!\times\!10^{-3}$ & 0.978 & $6.5200\!\times\!10^{-3}$ & 0.978 & $3.0310\!\times\!10^{-2}$ & 0.980\\
			256 & $4.4088\!\times\!10^{-3}$ & 0.989 & $3.2845\!\times\!10^{-3}$ & 0.989 & $1.5261\!\times\!10^{-2}$ & 0.990\\
			512 & $2.2126\!\times\!10^{-3}$ & 0.995 & $1.6484\!\times\!10^{-3}$ & 0.995 & $7.6566\!\times\!10^{-3}$ & 0.995\\
			1024 & $1.1084\!\times\!10^{-3}$ & 0.997 & $8.2573\!\times\!10^{-4}$ & 0.997 & $3.8349\!\times\!10^{-3}$ & 0.998\\
			\midrule
			$N$ & $\mathcal H_h$ & Order & $\mathcal E_h$ & Order & $e_\nabla$ & Order\\
			\midrule
			64 & $5.4091\!\times\!10^{-4}$ & --- & $5.7986\!\times\!10^{-4}$ & --- & $5.0134\!\times\!10^{-2}$ & ---\\
			128 & $1.3962\!\times\!10^{-4}$ & 1.954 & $1.4985\!\times\!10^{-4}$ & 1.952 & $2.5211\!\times\!10^{-2}$ & 0.992\\
			256 & $3.5462\!\times\!10^{-5}$ & 1.977 & $3.8083\!\times\!10^{-5}$ & 1.976 & $1.2641\!\times\!10^{-2}$ & 0.996\\
			512 & $8.9358\!\times\!10^{-6}$ & 1.989 & $9.5990\!\times\!10^{-6}$ & 1.988 & $6.3288\!\times\!10^{-3}$ & 0.998\\
			1024 & $2.2428\!\times\!10^{-6}$ & 1.994 & $2.4096\!\times\!10^{-6}$ & 1.994 & $3.1665\!\times\!10^{-3}$ & 0.999\\
			\bottomrule
		\end{tabular}
	\end{table}
	
	\subsection{Moving vortex problem}
	
	We next consider a moving vortex problem based on the profiles of
	Kadioglu, Klein, and Minion~\cite{kadioglu2008fourth}.
	The computational domain is $\Omega=(0,1)^2$ with periodic
	boundary conditions.  The vortex is initially centered at $(1/2,1/2)$
	and has radius $R=0.4$.
	For $x=(x_1,x_2)\in\Omega$, define the normalized radius
	$r=\sqrt{(x_1-1/2)^2+(x_2-1/2)^2}/R$.
	The initial density, velocity, and pressure are given by
	\begin{equation*}
		\begin{aligned}
			\varrho_0(x)
			&=
			\begin{cases}
				\frac12+\frac12(1-r^2)^6,&0\leq r<1,\\
				\frac12,&r\geq1,
			\end{cases}\\[1mm]
			\bm u_0(x)
			&=
			\begin{cases}
				(1,1)+\dfrac{1024}{R}r^5(1-r)^6
				\bigl(\tfrac12-x_2,x_1-\tfrac12\bigr),&0\leq r<1,\\
				(1,1),&r\geq1,
			\end{cases}\\[1mm]
			p_0(x)
			&=
			\begin{cases}
				1-\dfrac{1024^2}{2}\displaystyle\int_r^1
				\bigl[1+(1-z^2)^6\bigr]z^{11}(1-z)^{12}\,\mathrm dz,
				&0\leq r<1,\\
				1,&r\geq1.
			\end{cases}
		\end{aligned}
	\end{equation*}
	Set $E_0=p_0/(\gamma-1)+\varrho_0|\bm u_0|^2/2$ and
	$U_0=(\varrho_0,\varrho_0\bm u_0,E_0)^{\mathsf T}$.
	The exact solution is obtained by translating this initial state at
	velocity $(1,1)$:
	\begin{equation*}
		U^{\mathrm{ex}}(t,x)=U_0\bigl(x-t(1,1)\bigr),
	\end{equation*}
	where $U_0$ is extended periodically to $\mathbb R^2$.
	
\begin{figure}[htbp]
		\centering
		\includegraphics[width=0.465\linewidth]{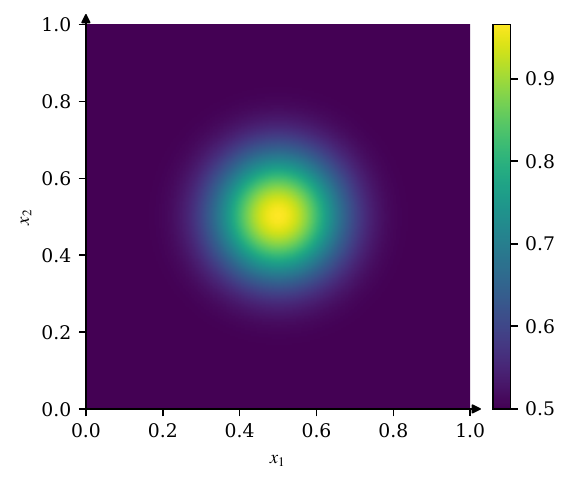}%
		\hspace{0.02\linewidth}%
		\includegraphics[width=0.465\linewidth]{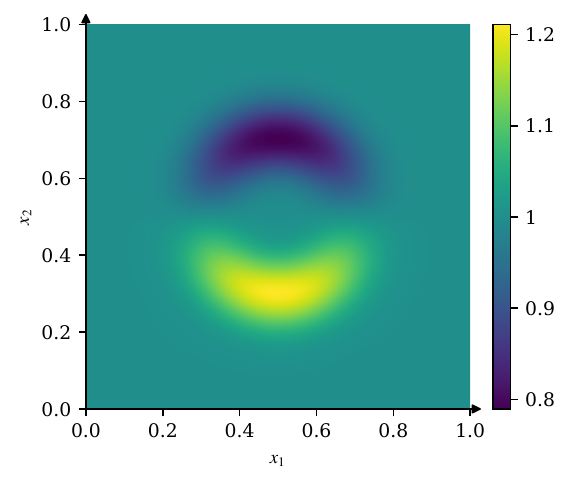}
		\caption{Moving vortex problem at
			$T=1$ on a mesh with $h=1/2048$.  Left: numerical density $\varrho_h$.
			Right: first component of the numerical velocity $u_{h,1}$.}
		\label{fig:moving-vortex-solution}
	\end{figure}

\begin{figure}[htbp]
		\centering
		\includegraphics[width=0.465\linewidth]{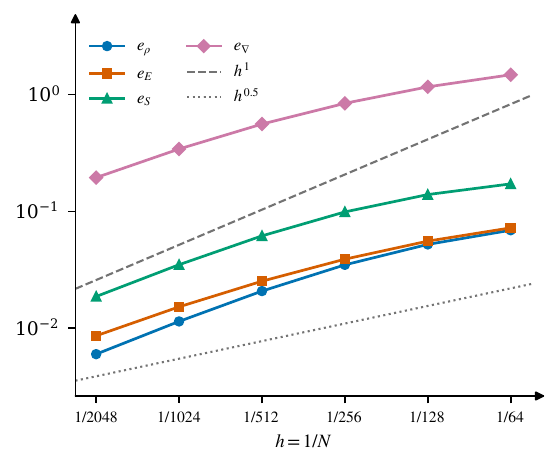}%
		\hspace{0.02\linewidth}%
		\includegraphics[width=0.465\linewidth]{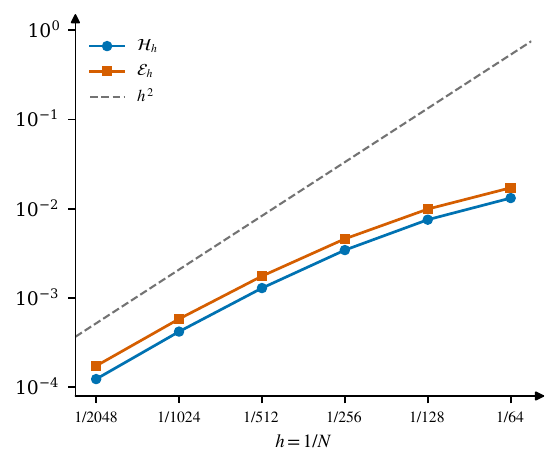}
		\caption{Convergence for the moving vortex problem at $T=1$.
			Left: final-time $L^2$ errors in density, total energy,
			and total entropy, together with the space--time discrete
			gradient error $e_\nabla$; dashed and dotted lines indicate $h$ and
			$h^{1/2}$, respectively.
			Right: relative entropy $\mathcal H_h$ and relative energy
			$\mathcal E_h$; the dashed line indicates $h^2$.}
		\label{fig:moving-vortex-convergence}
	\end{figure}

	We perform computations on uniform $N\times N$ meshes with
	$N=64,128,256,512,1024,2048$ and $h=1/N$ up to the final time $T=1$.
	At this time, the vortex has completed one translation period, so
	$U^{\mathrm{ex}}(1,\cdot)=U^{\mathrm{ex}}(0,\cdot)$.
	Figure~\ref{fig:moving-vortex-solution} shows the numerical density
	and first velocity component on the finest mesh.
	Table~\ref{tab:moving-vortex-T1} and
	Figure~\ref{fig:moving-vortex-convergence} report the final-time solution
	errors, relative entropy, relative energy, and space--time discrete
	gradient error.
	
	\begin{table}[!htbp]
		\centering
		\small
		\caption{Moving vortex problem at $T=1$: errors and convergence orders.
			Top: solution errors; bottom: relative entropy, relative energy,
			and space--time discrete gradient error.}
		\label{tab:moving-vortex-T1}
		\setlength{\tabcolsep}{5pt}
		\begin{tabular}{r rr rr rr}
			\toprule
			$N$ & $e_\varrho$ & Order & $e_E$ & Order & $e_S$ & Order\\
			\midrule
			64 & $6.9032\!\times\!10^{-2}$ & --- & $7.2307\!\times\!10^{-2}$ & --- & $1.7205\!\times\!10^{-1}$ & ---\\
			128 & $5.2197\!\times\!10^{-2}$ & 0.403 & $5.5697\!\times\!10^{-2}$ & 0.377 & $1.3938\!\times\!10^{-1}$ & 0.304\\
			256 & $3.4884\!\times\!10^{-2}$ & 0.581 & $3.9013\!\times\!10^{-2}$ & 0.514 & $9.9013\!\times\!10^{-2}$ & 0.493\\
			512 & $2.0804\!\times\!10^{-2}$ & 0.746 & $2.5282\!\times\!10^{-2}$ & 0.626 & $6.1756\!\times\!10^{-2}$ & 0.681\\
			1024 & $1.1443\!\times\!10^{-2}$ & 0.862 & $1.5253\!\times\!10^{-2}$ & 0.729 & $3.4984\!\times\!10^{-2}$ & 0.820\\
			2048 & $6.0036\!\times\!10^{-3}$ & 0.931 & $8.6224\!\times\!10^{-3}$ & 0.823 & $1.8693\!\times\!10^{-2}$ & 0.904\\
			\midrule
			$N$ & $\mathcal H_h$ & Order & $\mathcal E_h$ & Order & $e_\nabla$ & Order\\
			\midrule
			64 & $1.3161\!\times\!10^{-2}$ & --- & $1.7157\!\times\!10^{-2}$ & --- & $1.4777\!\times\!10^{0}$ & ---\\
			128 & $7.5335\!\times\!10^{-3}$ & 0.805 & $9.9054\!\times\!10^{-3}$ & 0.793 & $1.1643\!\times\!10^{0}$ & 0.344\\
			256 & $3.4383\!\times\!10^{-3}$ & 1.132 & $4.5952\!\times\!10^{-3}$ & 1.108 & $8.4155\!\times\!10^{-1}$ & 0.468\\
			512 & $1.2907\!\times\!10^{-3}$ & 1.414 & $1.7584\!\times\!10^{-3}$ & 1.386 & $5.5935\!\times\!10^{-1}$ & 0.589\\
			1024 & $4.1988\!\times\!10^{-4}$ & 1.620 & $5.8227\!\times\!10^{-4}$ & 1.595 & $3.4213\!\times\!10^{-1}$ & 0.709\\
			2048 & $1.2337\!\times\!10^{-4}$ & 1.767 & $1.7332\!\times\!10^{-4}$ & 1.748 & $1.9470\!\times\!10^{-1}$ & 0.813\\
			\bottomrule
		\end{tabular}
	\end{table}
	
	On the coarser meshes, the observed convergence orders for the solution
	errors, relative entropy, and relative energy are lower than the
	theoretical rates.  However, when the mesh is refined to $h=1/2048$,
	the orders for $e_\varrho$, $e_E$, and $e_S$ reach $0.931$, $0.823$,
	and $0.904$, respectively, while those for $\mathcal H_h$ and
	$\mathcal E_h$ reach $1.767$ and $1.748$, respectively.
	These values are close to the theoretical rates of one for the solution
	errors and two for the relative entropy and relative energy.
	The convergence order of the discrete gradient error also increases
	under mesh refinement, reaching $0.813$ on the finest pair of meshes,
	similarly as in the previous experiment.

	\FloatBarrier
	
	\appendix
	\section[Proof of the truncation-error lemma]{Proof of Lemma~\ref{lem:truncation}}
	\label{app:truncation-error}
	
	\begin{proof}
		
		Integrating \eqref{eq:system} over $I_j$ gives the exact cell balance
		\begin{equation}\label{eq:appendix-exact-cell-balance}
			\frac{\mathrm d\bu^{\mathrm{ex}}_j}{\mathrm dt}
			+\frac{\bff(\bu^{\mathrm{ex}}(t,x_{j+\frac12}))
				-\bff(\bu^{\mathrm{ex}}(t,x_{j-\frac12}))}{h}=0.
		\end{equation}
		At the right interface define the numerical-flux defect
		\begin{equation}\label{eq:appendix-interface-defect-definition}
			\boldsymbol\varepsilon_{j+\frac12}
			:=\widehat{\bff}(\bu^{\mathrm{ex}}_j,\bu^{\mathrm{ex}}_{j+1})
			-\bff(\bu^{\mathrm{ex}}(t,x_{j+\frac12})).
		\end{equation}
		Adding and subtracting the two numerical fluxes in
		\eqref{eq:appendix-exact-cell-balance}, we rewrite the cell balance as
		\begin{align*}
			\frac{\mathrm d\bu^{\mathrm{ex}}_j}{\mathrm dt}
			+\frac{\widehat{\bff}(\bu^{\mathrm{ex}}_j,\bu^{\mathrm{ex}}_{j+1})
				-\widehat{\bff}(\bu^{\mathrm{ex}}_{j-1},\bu^{\mathrm{ex}}_j)}h
			=\br_j, \qquad
			\br_j
			:=\frac{\boldsymbol\varepsilon_{j+\frac12}
				-\boldsymbol\varepsilon_{j-\frac12}}h.
		\end{align*}
		Thus it remains to prove
		$|\boldsymbol\varepsilon_{j+\frac12}
		-\boldsymbol\varepsilon_{j-\frac12}|\leq Ch^2$.
		
		Taylor's formula in the spatial variable and integration over the two
		adjacent cells yield
		\begin{align}
			\bu^{\mathrm{ex}}_j
			&=\bu^{\mathrm{ex}}(t,x_{j+\frac12})
			-\frac h2\partial_x\bu^{\mathrm{ex}}(t,x_{j+\frac12})
			+\frac{h^2}{6}\partial_{xx}\bu^{\mathrm{ex}}
			(t,x_{j+\frac12})+O(h^3),
			\label{eq:appendix-left-cell-average-expansion}\\
			\bu^{\mathrm{ex}}_{j+1}
			&=\bu^{\mathrm{ex}}(t,x_{j+\frac12})
			+\frac h2\partial_x\bu^{\mathrm{ex}}(t,x_{j+\frac12})
			+\frac{h^2}{6}\partial_{xx}\bu^{\mathrm{ex}}
			(t,x_{j+\frac12})+O(h^3).
			\notag
		\end{align}
		Taylor's formula in the
		state variable, together with
		\eqref{eq:appendix-left-cell-average-expansion}, gives
		\begin{align*}
			\bff(\bu^{\mathrm{ex}}_j)
			={}&\bff\bigl(\bu^{\mathrm{ex}}(t,x_{j+\frac12})\bigr)
			-\frac h2
			\DD\bff\bigl(\bu^{\mathrm{ex}}(t,x_{j+\frac12})\bigr)
			\partial_x\bu^{\mathrm{ex}}(t,x_{j+\frac12})\notag\\
			&+\frac{h^2}{6}
			\DD\bff\bigl(\bu^{\mathrm{ex}}(t,x_{j+\frac12})\bigr)
			\partial_{xx}\bu^{\mathrm{ex}}(t,x_{j+\frac12})\\
			&+\frac{h^2}{8}
			\DD^2\bff\bigl(\bu^{\mathrm{ex}}(t,x_{j+\frac12})\bigr)
			\left[
			\partial_x\bu^{\mathrm{ex}}(t,x_{j+\frac12}),
			\partial_x\bu^{\mathrm{ex}}(t,x_{j+\frac12})
			\right]+O(h^3),
		\end{align*}
		whereas
		\begin{align*}
			\bff(\bu^{\mathrm{ex}}_{j+1})
			={}&\bff\bigl(\bu^{\mathrm{ex}}(t,x_{j+\frac12})\bigr)
			+\frac h2
			\DD\bff\bigl(\bu^{\mathrm{ex}}(t,x_{j+\frac12})\bigr)
			\partial_x\bu^{\mathrm{ex}}(t,x_{j+\frac12})\notag\\
			&+\frac{h^2}{6}
			\DD\bff\bigl(\bu^{\mathrm{ex}}(t,x_{j+\frac12})\bigr)
			\partial_{xx}\bu^{\mathrm{ex}}(t,x_{j+\frac12})\\
			&+\frac{h^2}{8}
			\DD^2\bff\bigl(\bu^{\mathrm{ex}}(t,x_{j+\frac12})\bigr)
			\left[
			\partial_x\bu^{\mathrm{ex}}(t,x_{j+\frac12}),
			\partial_x\bu^{\mathrm{ex}}(t,x_{j+\frac12})
			\right]+O(h^3).
		\end{align*}
		The terms of order $h$ cancel when these two expansions are averaged.
		Hence
		\begin{align}
			\frac12\left[
			\bff(\bu^{\mathrm{ex}}_j)+\bff(\bu^{\mathrm{ex}}_{j+1})
			\right]
			={}&\bff\bigl(\bu^{\mathrm{ex}}(t,x_{j+\frac12})\bigr)
			+h^2\left[
			\frac16
			\DD\bff\bigl(\bu^{\mathrm{ex}}(t,x_{j+\frac12})\bigr)
			\partial_{xx}\bu^{\mathrm{ex}}(t,x_{j+\frac12})\right.\notag\\
			&\left.\hspace{5.5em}
			+\frac18
			\DD^2\bff\bigl(\bu^{\mathrm{ex}}(t,x_{j+\frac12})\bigr)
			\left[
			\partial_x\bu^{\mathrm{ex}}(t,x_{j+\frac12}),
			\partial_x\bu^{\mathrm{ex}}(t,x_{j+\frac12})
			\right]
			\right]
			+O(h^3).
			\label{eq:appendix-centered-flux-expansion}
		\end{align}
		The two cell-average expansions also give
		\begin{equation}\label{eq:appendix-state-jump-expansion}
			\bu^{\mathrm{ex}}_{j+1}-\bu^{\mathrm{ex}}_j
			=h\partial_x\bu^{\mathrm{ex}}(t,x_{j+\frac12})+O(h^3).
		\end{equation}
		Since $\bD$ is locally Lipschitz-continuous,
		\begin{equation}\label{eq:appendix-viscosity-expansion}
			\bD(\bu^{\mathrm{ex}}_j,\bu^{\mathrm{ex}}_{j+1})
			=\bD\bigl(
			\bu^{\mathrm{ex}}(t,x_{j+\frac12}),
			\bu^{\mathrm{ex}}(t,x_{j+\frac12})
			\bigr)+O(h).
		\end{equation}
		Multiplying \eqref{eq:appendix-state-jump-expansion} and
		\eqref{eq:appendix-viscosity-expansion}, we find
		\begin{equation}\label{eq:appendix-viscous-flux-expansion}
			\bD(\bu^{\mathrm{ex}}_j,\bu^{\mathrm{ex}}_{j+1})
			(\bu^{\mathrm{ex}}_{j+1}-\bu^{\mathrm{ex}}_j)
			=h\bD\bigl(
			\bu^{\mathrm{ex}}(t,x_{j+\frac12}),
			\bu^{\mathrm{ex}}(t,x_{j+\frac12})
			\bigr)
			\partial_x\bu^{\mathrm{ex}}(t,x_{j+\frac12})+O(h^2).
		\end{equation}
		Substituting \eqref{eq:appendix-centered-flux-expansion} and
		\eqref{eq:appendix-viscous-flux-expansion} into the matrix numerical
		flux \eqref{eq:matrix-flux} yields
		\begin{align*}
			\widehat{\bff}(\bu^{\mathrm{ex}}_j,\bu^{\mathrm{ex}}_{j+1})
			={}\bff\bigl(\bu^{\mathrm{ex}}(t,x_{j+\frac12})\bigr)
			-h\bD\bigl(
			\bu^{\mathrm{ex}}(t,x_{j+\frac12}),
			\bu^{\mathrm{ex}}(t,x_{j+\frac12})
			\bigr)
			\partial_x\bu^{\mathrm{ex}}(t,x_{j+\frac12})+O(h^2).
		\end{align*}
		Therefore the interface defect
		\eqref{eq:appendix-interface-defect-definition} has the form
		\begin{equation}\label{eq:interface-defect-matrix}
			\boldsymbol\varepsilon_{j+\frac12}
			=-h\bD(\bu^{\mathrm{ex}}(t,x_{j+\frac12}),
			\bu^{\mathrm{ex}}(t,x_{j+\frac12}))
			\partial_x\bu^{\mathrm{ex}}(t,x_{j+\frac12})+O(h^2).
		\end{equation}
		
		It remains to compare neighboring interfaces.  Since both the diagonal
		composition $x\mapsto\bD(\bu^{\mathrm{ex}}(t,x),
		\bu^{\mathrm{ex}}(t,x))$ and $\partial_x\bu^{\mathrm{ex}}$ are uniformly
		Lipschitz-continuous in $x$,
		\begin{align*}
			\left|
			\bD\bigl(
			\bu^{\mathrm{ex}}(t,x_{j+\frac12}),
			\bu^{\mathrm{ex}}(t,x_{j+\frac12})
			\bigr)
			\partial_x\bu^{\mathrm{ex}}(t,x_{j+\frac12})\right.
			\left.
			-\bD\bigl(
			\bu^{\mathrm{ex}}(t,x_{j-\frac12}),
			\bu^{\mathrm{ex}}(t,x_{j-\frac12})
			\bigr)
			\partial_x\bu^{\mathrm{ex}}(t,x_{j-\frac12})
			\right|
			\leq Ch.
		\end{align*}
		Subtracting \eqref{eq:interface-defect-matrix} at the two interfaces of
		$I_j$, we find
		\begin{align*}
			|\boldsymbol\varepsilon_{j+\frac12}
			-\boldsymbol\varepsilon_{j-\frac12}|
			&\leq h\left|
			\bD\bigl(
			\bu^{\mathrm{ex}}(t,x_{j+\frac12}),
			\bu^{\mathrm{ex}}(t,x_{j+\frac12})
			\bigr)
			\partial_x\bu^{\mathrm{ex}}(t,x_{j+\frac12})\right.\\
			&\hspace{5em}\left.
			-\bD\bigl(
			\bu^{\mathrm{ex}}(t,x_{j-\frac12}),
			\bu^{\mathrm{ex}}(t,x_{j-\frac12})
			\bigr)
			\partial_x\bu^{\mathrm{ex}}(t,x_{j-\frac12})
			\right|+Ch^2
			\leq Ch^2.
		\end{align*}
		Thus
		\begin{equation*}
			|\br_j|
			=\frac1h|\boldsymbol\varepsilon_{j+\frac12}
			-\boldsymbol\varepsilon_{j-\frac12}|
			\leq Ch,
		\end{equation*}
		which proves \eqref{eq:truncation-bound}.
	\end{proof}
	
	\section[Proof of the multi-dimensional error estimate]{Proof of Theorem~\ref{thm:multi}}
	\label{app:multidimensional-error-estimate}
	
	\begin{proof}
		We define the cell averages of the exact solution by
		\begin{equation*}
			\bu^{\mathrm{ex}}_{\boldsymbol j}(t)
			:=\frac1{|K_{\boldsymbol j}|}
			\int_{K_{\boldsymbol j}}\bu^{\mathrm{ex}}(t,x)\,\mathrm dx,
		\end{equation*}
		and denote
		\begin{equation}\label{eq:discrete-relative-entropy-multi}
			\mathcal H_h(t)
			:=h^d\sum_{\boldsymbol j\in\mathbb Z_N^d}
			\eta(\bu_{h,\boldsymbol j}(t)\mid
			\bu^{\mathrm{ex}}_{\boldsymbol j}(t)).
		\end{equation}
		
		\medskip
		\noindent\textbf{Step 1: Projected equation and truncation error.}
		Integrating \eqref{eq:system-multi} over $K_{\boldsymbol j}$ and using
		$|K_{\boldsymbol j}|=h|\sigma_{\boldsymbol j+\frac12\boldsymbol\xi_k}|$
		leads to the exact cell balance
		\begin{equation}\label{eq:exact-cell-balance-multi}
			\frac{\mathrm d\bu^{\mathrm{ex}}_{\boldsymbol j}}{\mathrm dt}
			+\frac1h\sum_{k=1}^d\left[
			\langle\bff^k(\bu^{\mathrm{ex}})\rangle_
			{\boldsymbol j+\frac12\boldsymbol\xi_k}
			-\langle\bff^k(\bu^{\mathrm{ex}})\rangle_
			{\boldsymbol j-\frac12\boldsymbol\xi_k}
			\right]=0,
		\end{equation}
		where, for a sufficiently regular function $g$, the face average is
		defined by
		\begin{equation*}
			\langle g\rangle_{\boldsymbol j+\frac12\boldsymbol\xi_k}
			:=\frac1{|\sigma_{\boldsymbol j+\frac12\boldsymbol\xi_k}|}
			\int_{\sigma_{\boldsymbol j+\frac12\boldsymbol\xi_k}}g\,\mathrm dS
			=\frac1{h^{d-1}}
			\int_{\sigma_{\boldsymbol j+\frac12\boldsymbol\xi_k}}g\,\mathrm dS.
		\end{equation*}
		Define the numerical-flux defect
		\begin{equation*}
			\boldsymbol\varepsilon^k_{
				\boldsymbol j+\frac12\boldsymbol\xi_k}
			:=\widehat{\bff}^{\,k}
			(\bu^{\mathrm{ex}}_{\boldsymbol j},
			\bu^{\mathrm{ex}}_{\boldsymbol j+\boldsymbol\xi_k})
			-\langle\bff^k(\bu^{\mathrm{ex}})\rangle_
			{\boldsymbol j+\frac12\boldsymbol\xi_k}.
		\end{equation*}
		Adding and subtracting the numerical fluxes in
		\eqref{eq:exact-cell-balance-multi} gives
		\begin{equation}\label{eq:projected-equation-multi}
			\frac{\mathrm d\bu^{\mathrm{ex}}_{\boldsymbol j}}{\mathrm dt}
			+\frac1h\sum_{k=1}^d\left[
			\widehat{\bff}^{\,k}
			(\bu^{\mathrm{ex}}_{\boldsymbol j},
			\bu^{\mathrm{ex}}_{\boldsymbol j+\boldsymbol\xi_k})
			-\widehat{\bff}^{\,k}
			(\bu^{\mathrm{ex}}_{\boldsymbol j-\boldsymbol\xi_k},
			\bu^{\mathrm{ex}}_{\boldsymbol j})
			\right]=\br_{\boldsymbol j},
		\end{equation}
		where
		\begin{equation}\label{eq:multi-residual-definition}
			\br_{\boldsymbol j}
			:=\frac1h\sum_{k=1}^d\left[
			\boldsymbol\varepsilon^k_{
				\boldsymbol j+\frac12\boldsymbol\xi_k}
			-\boldsymbol\varepsilon^k_{
				\boldsymbol j-\frac12\boldsymbol\xi_k}
			\right].
		\end{equation}
		
		The estimate of this defect is the directional analogue of the
		one-dimensional calculation in the proof of
		Lemma~\ref{lem:truncation}; see Appendix~\ref{app:truncation-error}.
		Indeed, fix $k$, average first in the variables transverse to the face,
		and apply the same Taylor expansion in the normal variable $x_k$.
		The order-$h$ terms in the centered flux cancel, while local
		Lipschitz continuity of $\bD^k$ implies, uniformly in
		$\boldsymbol j$, $k$, and $t$,
		\begin{align}
			\boldsymbol\varepsilon^k_{
				\boldsymbol j+\frac12\boldsymbol\xi_k}
			={}&-h\bD^k\left(
			\langle\bu^{\mathrm{ex}}\rangle_
			{\boldsymbol j+\frac12\boldsymbol\xi_k},
			\langle\bu^{\mathrm{ex}}\rangle_
			{\boldsymbol j+\frac12\boldsymbol\xi_k}\right)
			\langle\partial_{x_k}\bu^{\mathrm{ex}}\rangle_
			{\boldsymbol j+\frac12\boldsymbol\xi_k}
			+O(h^2).
			\label{eq:multi-interface-defect-expansion}
		\end{align}
		By the regularity of the exact solution and $\bD^k$, the leading term
		in \eqref{eq:multi-interface-defect-expansion} is uniformly
		Lipschitz-continuous with respect to the face location.  Hence $\left|
		\boldsymbol\varepsilon^k_{
			\boldsymbol j+\frac12\boldsymbol\xi_k}
		-\boldsymbol\varepsilon^k_{
			\boldsymbol j-\frac12\boldsymbol\xi_k}
		\right|\leq Ch^2$.
		Summing over $k$ in \eqref{eq:multi-residual-definition} therefore
		proves
		\begin{equation}\label{eq:truncation-bound-multi}
			\max_{\boldsymbol j}|\br_{\boldsymbol j}(t)|\leq Ch,
			\qquad 0\leq t\leq T.
		\end{equation}
		
		\medskip
		\noindent\textbf{Step 2: Numerical entropy dissipation.}
		The entropy dissipation evaluated at the frozen states is nonnegative
		for all sufficiently small $h$:
		\begin{equation*}
			\mathcal P^k\left(
			\bu_{h,\boldsymbol j},
			\bu_{h,\boldsymbol j+\boldsymbol\xi_k}
			+\bu^{\mathrm{ex}}_{\boldsymbol j}
			-\bu^{\mathrm{ex}}_{\boldsymbol j+\boldsymbol\xi_k}
			\right)\geq0.
		\end{equation*}
		Indeed, the smoothness of the exact solution implies
		\begin{equation*}
			\left|
			\bu^{\mathrm{ex}}_{\boldsymbol j}
			-\bu^{\mathrm{ex}}_{\boldsymbol j+\boldsymbol\xi_k}
			\right|\leq Ch.
		\end{equation*}
		Since the numerical states lie in
		$\mathcal{K}\subset\operatorname{int}\mathcal{K}_{*}$, both arguments
		of $\mathcal P^k$ belong to $\mathcal{K}_{*}$ for sufficiently small
		$h$.
		
		\medskip
		\noindent\textbf{Step 3: Relative entropy estimate.}
		Set
		\begin{equation*}
			\be_{\boldsymbol j}
			:=\bu_{h,\boldsymbol j}-\bu^{\mathrm{ex}}_{\boldsymbol j},
			\qquad
			\bw_{\boldsymbol j}
			:=\DD\eta(\bu_{h,\boldsymbol j})
			-\DD\eta(\bu^{\mathrm{ex}}_{\boldsymbol j}),
			\qquad
			\bS_{\boldsymbol j}:=\DD^2\eta(\bu^{\mathrm{ex}}_{\boldsymbol j}).
		\end{equation*}
		Differentiating \eqref{eq:discrete-relative-entropy-multi}, we obtain
		\begin{align}
			\frac{\mathrm d}{\mathrm dt}\mathcal H_h
			=h^d\sum_{\boldsymbol j}\left[
			\bw_{\boldsymbol j}\cdot
			\frac{\mathrm d\bu_{h,\boldsymbol j}}{\mathrm dt}
			-(\bS_{\boldsymbol j}\be_{\boldsymbol j})\cdot
			\frac{\mathrm d\bu^{\mathrm{ex}}_{\boldsymbol j}}
			{\mathrm dt}
			\right].
			\label{eq:multi-relative-entropy-derivative}
		\end{align}
		Substitute \eqref{eq:fv-multi} and
		\eqref{eq:projected-equation-multi} into
		\eqref{eq:multi-relative-entropy-derivative}.  Periodic summation by
		parts in every coordinate direction yields
		\begin{equation}\label{eq:multi-relative-decomposition}
			\frac{\mathrm d}{\mathrm dt}\mathcal H_h
			=\sum_{k=1}^d\mathcal I_k+\mathcal R,
		\end{equation}
		where
		\begin{align*}
			\mathcal I_k
			:=&h^{d-1}\sum_{\boldsymbol j}\Big[
			(\bw_{\boldsymbol j+\boldsymbol\xi_k}-\bw_{\boldsymbol j})
			\cdot\widehat{\bff}^{\,k}
			(\bu_{h,\boldsymbol j},
			\bu_{h,\boldsymbol j+\boldsymbol\xi_k})
			-(\bS_{\boldsymbol j+\boldsymbol\xi_k}
			\be_{\boldsymbol j+\boldsymbol\xi_k}
			-\bS_{\boldsymbol j}\be_{\boldsymbol j})
			\cdot\widehat{\bff}^{\,k}
			(\bu^{\mathrm{ex}}_{\boldsymbol j},
			\bu^{\mathrm{ex}}_{\boldsymbol j+\boldsymbol\xi_k})
			\Big],
			\\
			\mathcal R
			:=&-h^d\sum_{\boldsymbol j}
			(\bS_{\boldsymbol j}\be_{\boldsymbol j})
			\cdot\br_{\boldsymbol j}.
			\notag
		\end{align*}
		
		Fix a direction $k$.  For each face, apply the local
		calculation in the proof of Theorem~\ref{thm:relative-entropy} with
		\begin{equation*}
			\bz_L=\bu^{\mathrm{ex}}_{\boldsymbol j},
			\qquad
			\bz_R=\bu^{\mathrm{ex}}_{
				\boldsymbol j+\boldsymbol\xi_k},
			\qquad
			\be_L=\be_{\boldsymbol j},
			\qquad
			\be_R=\be_{\boldsymbol j+\boldsymbol\xi_k},
		\end{equation*}
		and with the directional quantities
		$\bff^k$, $q^k$, $\bD^k$, and $\mathcal P^k$.
		Define $\delta^k_{\boldsymbol j}
		:=|\bu^{\mathrm{ex}}_{
			\boldsymbol j+\boldsymbol\xi_k}
		-\bu^{\mathrm{ex}}_{\boldsymbol j}|$.
		The smoothness of the exact solution gives
		\begin{equation}\label{eq:multi-exact-jump-bound}
			\delta^k_{\boldsymbol j}
			\leq h\|\partial_{x_k}\bu^{\mathrm{ex}}(t)\|_{L^\infty}
			\leq Ch.
		\end{equation}
		The dissipation and flux
		remainder estimates
		\eqref{eq:matrix-production-remainder} and
		\eqref{eq:matrix-flux-remainder} give
		\begin{align*}
			&\sum_{\boldsymbol j}\Big[
			(\bw_{\boldsymbol j+\boldsymbol\xi_k}-\bw_{\boldsymbol j})
			\cdot\widehat{\bff}^{\,k}
			(\bu_{h,\boldsymbol j},
			\bu_{h,\boldsymbol j+\boldsymbol\xi_k})
			-(\bS_{\boldsymbol j+\boldsymbol\xi_k}
			\be_{\boldsymbol j+\boldsymbol\xi_k}
			-\bS_{\boldsymbol j}\be_{\boldsymbol j})
			\cdot\widehat{\bff}^{\,k}
			(\bu^{\mathrm{ex}}_{\boldsymbol j},
			\bu^{\mathrm{ex}}_{\boldsymbol j+\boldsymbol\xi_k})
			\Big]\\
			\leq&
			-\sum_{\boldsymbol j}\mathcal P^k
			(\bu_{h,\boldsymbol j},
			\bu^{\mathrm{ex}}_{\boldsymbol j}
			+\be_{\boldsymbol j+\boldsymbol\xi_k})
			+C\sum_{\boldsymbol j}\delta^k_{\boldsymbol j}
			(|\be_{\boldsymbol j}|^2
			+|\be_{\boldsymbol j+\boldsymbol\xi_k}|^2)
			+C\sum_{\boldsymbol j}(\delta^k_{\boldsymbol j})^2
			(|\be_{\boldsymbol j}|
			+|\be_{\boldsymbol j+\boldsymbol\xi_k}|).
		\end{align*}
		Multiplying by $h^{d-1}$ yields
		\begin{align}
			\mathcal I_k
			\leq{}&-h^{d-1}\sum_{\boldsymbol j}\mathcal P^k
			(\bu_{h,\boldsymbol j},
			\bu^{\mathrm{ex}}_{\boldsymbol j}
			+\be_{\boldsymbol j+\boldsymbol\xi_k})
			+Ch^{d-1}\sum_{\boldsymbol j}\delta^k_{\boldsymbol j}
			(|\be_{\boldsymbol j}|^2
			+|\be_{\boldsymbol j+\boldsymbol\xi_k}|^2)
			+Ch^{d-1}\sum_{\boldsymbol j}(\delta^k_{\boldsymbol j})^2
			(|\be_{\boldsymbol j}|
			+|\be_{\boldsymbol j+\boldsymbol\xi_k}|).
			\label{eq:multi-interface-pre-estimate}
		\end{align}
		By \eqref{eq:multi-exact-jump-bound} and the discrete
		Cauchy--Schwarz inequality, the two remainder terms in
		\eqref{eq:multi-interface-pre-estimate} satisfy
		\begin{align*}
			h^{d-1}\sum_{\boldsymbol j}\delta^k_{\boldsymbol j}
			(|\be_{\boldsymbol j}|^2
			+|\be_{\boldsymbol j+\boldsymbol\xi_k}|^2)
			\leq C\mathcal H_h, \qquad
			h^{d-1}\sum_{\boldsymbol j}(\delta^k_{\boldsymbol j})^2
			(|\be_{\boldsymbol j}|
			+|\be_{\boldsymbol j+\boldsymbol\xi_k}|)
			\leq Ch\mathcal H_h^{1/2}
			\leq C\mathcal H_h+Ch^2.
		\end{align*}
		Consequently,
		\begin{equation}\label{eq:multi-interface-final-k}
			\mathcal I_k
			\leq-h^{d-1}\sum_{\boldsymbol j}\mathcal P^k
			(\bu_{h,\boldsymbol j},
			\bu^{\mathrm{ex}}_{\boldsymbol j}
			+\be_{\boldsymbol j+\boldsymbol\xi_k})
			+C\mathcal H_h+Ch^2.
		\end{equation}
		
		For the residual term, the matrices $\bS_{\boldsymbol j}$ are
		uniformly bounded.  Hence
		\begin{align}
			|\mathcal R|
			\leq Ch^d\sum_{\boldsymbol j}
			|\be_{\boldsymbol j}||\br_{\boldsymbol j}|
			\leq Ch^d\sum_{\boldsymbol j}|\be_{\boldsymbol j}|^2
			+Ch^d\sum_{\boldsymbol j}|\br_{\boldsymbol j}|^2
			\leq C\mathcal H_h
			+Ch^d\sum_{\boldsymbol j}|\br_{\boldsymbol j}|^2.
			\label{eq:multi-residual-estimate}
		\end{align}
		Combining \eqref{eq:multi-relative-decomposition},
		\eqref{eq:multi-interface-final-k}, and
		\eqref{eq:multi-residual-estimate} gives
		\begin{align}
			\frac{\mathrm d}{\mathrm dt}\mathcal H_h
			+h^{d-1}\sum_{\boldsymbol j}\sum_{k=1}^d\mathcal P^k
			(\bu_{h,\boldsymbol j},
			\bu^{\mathrm{ex}}_{\boldsymbol j}
			+\be_{\boldsymbol j+\boldsymbol\xi_k})
			\leq C\mathcal H_h
			+Ch^d\sum_{\boldsymbol j}|\br_{\boldsymbol j}|^2+Ch^2.
			\label{eq:relative-entropy-multi-final}
		\end{align}
		
		\medskip
		\noindent\textbf{Step 4: Gronwall argument and the $L^2$ estimate.}
		The periodic torus contains $N^d=h^{-d}$ cells.  Therefore
		\eqref{eq:truncation-bound-multi} implies
		\begin{equation*}
			h^d\sum_{\boldsymbol j}|\br_{\boldsymbol j}(t)|^2
			\leq h^d h^{-d}C h^2=Ch^2.
		\end{equation*}
		By the cell-average initialization,
		\begin{equation*}
			\bu_{h,\boldsymbol j}(0)
			=\bu^{\mathrm{ex}}_{\boldsymbol j}(0),
			\qquad
			\mathcal H_h(0)=0.
		\end{equation*}
		Dropping the nonnegative dissipation terms in
		\eqref{eq:relative-entropy-multi-final} and applying Gronwall's
		inequality yields
		\begin{equation}\label{eq:multi-relative-bound}
			\sup_{0\leq t\leq T}\mathcal H_h(t)\leq Ch^2.
		\end{equation}
		Uniform convexity implies
		\begin{equation*}
			\|\bu_h-\Pi_h\bu^{\mathrm{ex}}\|_{L^2(\mathbb T^d)}^2
			=h^d\sum_{\boldsymbol j}|\be_{\boldsymbol j}|^2
			\leq C\mathcal H_h.
		\end{equation*}
		The Cartesian cell-average projection satisfies
		\begin{equation*}
			\|\Pi_h\bu^{\mathrm{ex}}-\bu^{\mathrm{ex}}\|_{L^2(\mathbb T^d)}
			\leq Ch\|\nabla\bu^{\mathrm{ex}}\|_{L^2(\mathbb T^d)}.
		\end{equation*}
		Combining these two estimates with
		\eqref{eq:multi-relative-bound} and the triangle inequality proves
		\eqref{eq:optimal-multi}.
	\end{proof}
	
	\section[Proof of the relative energy inequality]{Proof of Theorem~\ref{thm:euler-relative-energy-inequality}}
	\label{app:euler-relative-energy-inequality}
	
	\begin{proof}
		For the cell-average projection $\widetilde U_{\boldsymbol j}$ of the
		exact solution, a calculation similar to that leading to
		\eqref{eq:projected-equation-multi} yields the scheme
		\begin{equation}\label{eq:euler-projected-equation}
			\frac{\mathrm d\widetilde{U}_{\boldsymbol j}}{\mathrm dt}
			+\frac1h\sum_{k=1}^d\left[
			\widehat{F}^{\,k}
			(\widetilde{U}_{\boldsymbol j},
			\widetilde{U}_{\boldsymbol j+\boldsymbol\xi_k})
			-\widehat{F}^{\,k}
			(\widetilde{U}_{\boldsymbol j-\boldsymbol\xi_k},
			\widetilde{U}_{\boldsymbol j})
			\right]
			=R_{\boldsymbol j},
		\end{equation}
		where the residual $R_{\boldsymbol j}$ satisfies
		\begin{equation*}
			\max_{0\leq t\leq T}\max_{\boldsymbol j}
			|R_{\boldsymbol j}(t)|\leq Ch,
			\qquad
			h^d\sum_{\boldsymbol j}
			|R_{\boldsymbol j}(t)|^2\leq Ch^2.
		\end{equation*}
		
		For brevity, we write
		\begin{equation*}
			\bw_{\boldsymbol j}:=
			\bz(U_{h,\boldsymbol j})-\bz(\widetilde{U}_{\boldsymbol j}),
			\qquad
			\bA_{\boldsymbol j}
			:=\DD^2\eta(\widetilde{U}_{\boldsymbol j}),
		\end{equation*}
		where $\bz(U_{h,\boldsymbol j})$ is the corresponding entropy variable, the same notation holds for $\bz(\widetilde{U}_{\boldsymbol j})$.
		Differentiating \eqref{eq:euler-discrete-relative-energy} gives
		\begin{align*}
			\frac{\mathrm d}{\mathrm dt}\mathcal E_h
			=h^d\sum_{\boldsymbol j}
			\frac{\mathrm d\widetilde\vartheta_{\boldsymbol j}}{\mathrm dt}
			\eta
			(U_{h,\boldsymbol j}\mid\widetilde{U}_{\boldsymbol j})
			+h^d\sum_{\boldsymbol j}\widetilde\vartheta_{\boldsymbol j}
			\left[
			\bw_{\boldsymbol j}\cdot
			\frac{\mathrm dU_{h,\boldsymbol j}}{\mathrm dt}
			-(\bA_{\boldsymbol j}\be_{\boldsymbol j})\cdot
			\frac{\mathrm d\widetilde{U}_{\boldsymbol j}}{\mathrm dt}
			\right].
		\end{align*}
		Substituting \eqref{eq:fv-multi} and
		\eqref{eq:euler-projected-equation} into this identity, we obtain
		\begin{equation}\label{eq:euler-relative-energy-decomposition}
			\frac{\mathrm d}{\mathrm dt}\mathcal E_h
			=\sum_{k=1}^d\mathcal I_{\widetilde\vartheta,k}
			+\mathcal R_{\widetilde\vartheta}+\mathcal R_{\mathrm{proj}},
		\end{equation}
		where
		\begin{align}
			\mathcal I_{\widetilde\vartheta,k}
			&:=h^{d-1}\sum_{\boldsymbol j}\Big[
			\jump{\widetilde\vartheta\bw}_{
				\boldsymbol j+\frac12\boldsymbol\xi_k}
			\cdot\widehat{F}^{\,k}
			(U_{h,\boldsymbol j},
			U_{h,\boldsymbol j+\boldsymbol\xi_k})
			-
			\jump{\widetilde\vartheta\bA\be}_{
				\boldsymbol j+\frac12\boldsymbol\xi_k}
			\cdot\widehat{F}^{\,k}
			(\widetilde{U}_{\boldsymbol j},
			\widetilde{U}_{\boldsymbol j+\boldsymbol\xi_k})
			\Big],                                                     \label{eq:euler-weighted-interface-term}\\
			\mathcal R_{\widetilde\vartheta}
			&:=h^d\sum_{\boldsymbol j}
			\frac{\mathrm d\widetilde\vartheta_{\boldsymbol j}}{\mathrm dt}
			\eta(U_{h,\boldsymbol j}\mid\widetilde{U}_{\boldsymbol j}), \qquad
			\mathcal R_{\mathrm{proj}}
			:=-h^d\sum_{\boldsymbol j}\widetilde\vartheta_{\boldsymbol j}
			(\bA_{\boldsymbol j}\be_{\boldsymbol j})
			\cdot R_{\boldsymbol j}.                                  \notag
		\end{align}
		The term \eqref{eq:euler-weighted-interface-term} can be decomposed into
		\begin{align}
			\mathcal I_{\widetilde\vartheta,k}
			={}&
			h^{d-1}\sum_{\boldsymbol j}
			\avs{\widetilde\vartheta}_{
				\boldsymbol j+\frac12\boldsymbol\xi_k}
			\Big[
			\jump{\bw}_{
				\boldsymbol j+\frac12\boldsymbol\xi_k}
			\cdot
			\widehat{F}^{\,k}
			(U_{h,\boldsymbol j},
			U_{h,\boldsymbol j+\boldsymbol\xi_k})
			-
			\jump{\bA\be}_{
				\boldsymbol j+\frac12\boldsymbol\xi_k}
			\cdot
			\widehat{F}^{\,k}
			(\widetilde{U}_{\boldsymbol j},
			\widetilde{U}_{\boldsymbol j+\boldsymbol\xi_k})
			\Big]\notag\\
			&+
			h^{d-1}\sum_{\boldsymbol j}
			\jump{\widetilde\vartheta}_{
				\boldsymbol j+\frac12\boldsymbol\xi_k}
			\Big[
			\avs{\bw}_{
				\boldsymbol j+\frac12\boldsymbol\xi_k}
			\cdot
			\widehat{F}^{\,k}
			(U_{h,\boldsymbol j},
			U_{h,\boldsymbol j+\boldsymbol\xi_k})
			-
			\avs{\bA\be}_{
				\boldsymbol j+\frac12\boldsymbol\xi_k}
			\cdot
			\widehat{F}^{\,k}
			(\widetilde{U}_{\boldsymbol j},
			\widetilde{U}_{\boldsymbol j+\boldsymbol\xi_k})
			\Big].
			\label{eq:euler-weighted-interface-splitting}
		\end{align}
		For the first term on the right-hand side of
		\eqref{eq:euler-weighted-interface-splitting}, we use an argument
		similar to that leading to \eqref{eq:multi-interface-final-k}.
		However, because of the temperature weights, the entropy-potential
		terms no longer vanish separately by periodicity as in the derivations
		of \eqref{eq:interface-first-decomposition} and
		\eqref{eq:interface-I2-exact}.  The two additional terms to be handled are
		\begin{align*}
			\mathcal T_{1,k}
			&:=h^{d-1}\sum_{\boldsymbol j}
			\avs{\widetilde\vartheta}_{\boldsymbol j+\frac12\boldsymbol\xi_k}
			\jump{\psi^k(U_h)-\psi^k(\widetilde U)}_{
				\boldsymbol j+\frac12\boldsymbol\xi_k}
			=-\frac{h^{d-1}}2\sum_{\boldsymbol j}
			\bigl(\widetilde\vartheta_{\boldsymbol j+\boldsymbol\xi_k}
			-\widetilde\vartheta_{\boldsymbol j-\boldsymbol\xi_k}\bigr)
			\bigl[\psi^k(U_{h,\boldsymbol j})
			-\psi^k(\widetilde U_{\boldsymbol j})\bigr],\\
			\mathcal T_{2,k}
			&:=-h^{d-1}\sum_{\boldsymbol j}
			\avs{\widetilde\vartheta}_{\boldsymbol j+\frac12\boldsymbol\xi_k}
			\jump{\DD\psi^k(\widetilde U)\cdot\be}_{
				\boldsymbol j+\frac12\boldsymbol\xi_k}
			=\frac{h^{d-1}}2\sum_{\boldsymbol j}
			\bigl(\widetilde\vartheta_{\boldsymbol j+\boldsymbol\xi_k}
			-\widetilde\vartheta_{\boldsymbol j-\boldsymbol\xi_k}\bigr)
			\DD\psi^k(\widetilde U_{\boldsymbol j})\cdot\be_{\boldsymbol j}.
		\end{align*}
		For the Euler system, $\psi^k(U)=m_k$ is linear. Hence,
		\begin{equation*}
			\psi^k(U_{h,\boldsymbol j})
			-\psi^k(\widetilde U_{\boldsymbol j})
			-\DD\psi^k(\widetilde U_{\boldsymbol j})
			\cdot\be_{\boldsymbol j}=0.
		\end{equation*}
		Consequently, $\mathcal T_{1,k}+\mathcal T_{2,k}=0$.
		The remaining dissipation and flux remainders are bounded by
		\eqref{eq:matrix-production-remainder} and
		\eqref{eq:matrix-flux-remainder}.
		The regularity of the strong solution and smoothness of the temperature
		map on the state space imply
		\begin{equation}\label{eq:euler-projected-temperature-bounds}
			0<\widetilde\vartheta_*
			\leq\widetilde\vartheta_{\boldsymbol j}
			\leq\widetilde\vartheta^*,
			\qquad
			\left|\frac{\mathrm d\widetilde\vartheta_{\boldsymbol j}}
			{\mathrm dt}\right|
			\leq C,
			\qquad
			|\widetilde\vartheta_{\boldsymbol j+\boldsymbol\xi_k}
			-\widetilde\vartheta_{\boldsymbol j}|\leq Ch.
		\end{equation}
		Estimating the remaining terms as in the derivation of
		\eqref{eq:multi-interface-final-k} and using the bounds above, we obtain
		\begin{align}
			&h^{d-1}\sum_{\boldsymbol j}
			\avs{\widetilde\vartheta}_{
				\boldsymbol j+\frac12\boldsymbol\xi_k}
			\Big[
			\jump{\bw}_{\boldsymbol j+\frac12\boldsymbol\xi_k}
			\cdot
			\widehat{F}^{\,k}
			(U_{h,\boldsymbol j},
			U_{h,\boldsymbol j+\boldsymbol\xi_k})
			-
			\jump{\bA\be}_{\boldsymbol j+\frac12\boldsymbol\xi_k}
			\cdot
			\widehat{F}^{\,k}
			(\widetilde{U}_{\boldsymbol j},
			\widetilde{U}_{\boldsymbol j+\boldsymbol\xi_k})
			\Big]\notag\\
			&\leq
			-h^{d-1}\sum_{\boldsymbol j}
			\avs{\widetilde\vartheta}_{
				\boldsymbol j+\frac12\boldsymbol\xi_k}
			\mathcal P^k(U_{h,\boldsymbol j},
			\widetilde U_{\boldsymbol j}
			+\be_{\boldsymbol j+\boldsymbol\xi_k})
			+C\mathcal E_h+Ch^2.
			\label{eq:euler-main-interface-estimate}
		\end{align}
		
		Then we estimate the second term in
		\eqref{eq:euler-weighted-interface-splitting}.  First, the smoothness
		of the exact solution ensures that
		\[
		\left|
		\widetilde\vartheta_{\boldsymbol j+\boldsymbol\xi_k}
		-
		\widetilde\vartheta_{\boldsymbol j}
		\right|
		\leq Ch.
		\]
		Second, applying Taylor's formula to the entropy variable, we find
		\[
		\left|
		\bw_{\boldsymbol j}
		-
		\bA_{\boldsymbol j}\be_{\boldsymbol j}
		\right|
		+
		\left|
		\bw_{\boldsymbol j+\boldsymbol\xi_k}
		-
		\bA_{\boldsymbol j+\boldsymbol\xi_k}
		\be_{\boldsymbol j+\boldsymbol\xi_k}
		\right|
		\leq
		C\left(
		|\be_{\boldsymbol j}|^2
		+
		|\be_{\boldsymbol j+\boldsymbol\xi_k}|^2
		\right),
		\qquad
		|\bw_{\boldsymbol j}|
		+
		|\bw_{\boldsymbol j+\boldsymbol\xi_k}|
		\leq
		C\left(
		|\be_{\boldsymbol j}|
		+
		|\be_{\boldsymbol j+\boldsymbol\xi_k}|
		\right).
		\]
		Third, the Lipschitz continuity of the numerical
		flux allows us to estimate
		\begin{align*}
			&
			\left|
			\widehat{F}^{\,k}
			(U_{h,\boldsymbol j},
			U_{h,\boldsymbol j+\boldsymbol\xi_k})
			\right|
			+
			\left|
			\widehat{F}^{\,k}
			(\widetilde{U}_{\boldsymbol j},
			\widetilde{U}_{\boldsymbol j+\boldsymbol\xi_k})
			\right|
			\leq C,
			\\
			&
			\left|
			\widehat{F}^{\,k}
			(U_{h,\boldsymbol j},
			U_{h,\boldsymbol j+\boldsymbol\xi_k})
			-
			\widehat{F}^{\,k}
			(\widetilde{U}_{\boldsymbol j},
			\widetilde{U}_{\boldsymbol j+\boldsymbol\xi_k})
			\right|
			\leq
			C\left(
			|\be_{\boldsymbol j}|
			+
			|\be_{\boldsymbol j+\boldsymbol\xi_k}|
			\right).
		\end{align*}
		It follows that
		\begin{align*}
			&\Bigg|
			\avs{\bw}_{
				\boldsymbol j+\frac12\boldsymbol\xi_k}
			\cdot
			\widehat{F}^{\,k}
			(U_{h,\boldsymbol j},
			U_{h,\boldsymbol j+\boldsymbol\xi_k})
			-
			\avs{\bA\be}_{
				\boldsymbol j+\frac12\boldsymbol\xi_k}
			\cdot
			\widehat{F}^{\,k}
			(\widetilde{U}_{\boldsymbol j},
			\widetilde{U}_{\boldsymbol j+\boldsymbol\xi_k})
			\Bigg|\notag\\
			&\leq
			\left|
			\avs{\bw}_{
				\boldsymbol j+\frac12\boldsymbol\xi_k}
			-
			\avs{\bA\be}_{
				\boldsymbol j+\frac12\boldsymbol\xi_k}
			\right|
			\left|
			\widehat{F}^{\,k}
			(\widetilde{U}_{\boldsymbol j},
			\widetilde{U}_{\boldsymbol j+\boldsymbol\xi_k})
			\right|
			+
			\left|
			\avs{\bw}_{
				\boldsymbol j+\frac12\boldsymbol\xi_k}
			\right|
			\left|
			\widehat{F}^{\,k}
			(U_{h,\boldsymbol j},
			U_{h,\boldsymbol j+\boldsymbol\xi_k})
			-
			\widehat{F}^{\,k}
			(\widetilde{U}_{\boldsymbol j},
			\widetilde{U}_{\boldsymbol j+\boldsymbol\xi_k})
			\right|\notag\\
			&\leq
			C\left(
			|\be_{\boldsymbol j}|^2
			+
			|\be_{\boldsymbol j+\boldsymbol\xi_k}|^2
			\right).
		\end{align*}
		Therefore, the second term in
		\eqref{eq:euler-weighted-interface-splitting} satisfies
		\begin{align}
			&\Bigg|
			h^{d-1}\sum_{\boldsymbol j}
			\jump{\widetilde\vartheta}_{
				\boldsymbol j+\frac12\boldsymbol\xi_k}
			\Big[
			\avs{\bw}_{
				\boldsymbol j+\frac12\boldsymbol\xi_k}
			\cdot
			\widehat{F}^{\,k}
			(U_{h,\boldsymbol j},
			U_{h,\boldsymbol j+\boldsymbol\xi_k})
			-
			\avs{\bA\be}_{
				\boldsymbol j+\frac12\boldsymbol\xi_k}
			\cdot
			\widehat{F}^{\,k}
			(\widetilde{U}_{\boldsymbol j},
			\widetilde{U}_{\boldsymbol j+\boldsymbol\xi_k})
			\Big]
			\Bigg|
			\leq
			Ch^d\sum_{\boldsymbol j}|\be_{\boldsymbol j}|^2
			\leq C\mathcal E_h.
			\label{eq:euler-temperature-interface-estimate}
		\end{align}
		Combining \eqref{eq:euler-weighted-interface-splitting},
		\eqref{eq:euler-main-interface-estimate}, and
		\eqref{eq:euler-temperature-interface-estimate} gives
		\begin{equation}\label{eq:euler-weighted-interface-final}
			\mathcal I_{\widetilde\vartheta,k}
			\leq
			-h^{d-1}\sum_{\boldsymbol j}
			\avs{\widetilde\vartheta}_{
				\boldsymbol j+\frac12\boldsymbol\xi_k}
			\mathcal P^k(U_{h,\boldsymbol j},
			\widetilde U_{\boldsymbol j}
			+\be_{\boldsymbol j+\boldsymbol\xi_k})
			+
			C\mathcal E_h+Ch^2.
		\end{equation}
		Furthermore, the bound on the time derivative of the projected
		temperature in \eqref{eq:euler-projected-temperature-bounds} implies
		\begin{align}
			|\mathcal R_{\widetilde\vartheta}|
			\leq Ch^d\sum_{\boldsymbol j}
			\eta(U_{h,\boldsymbol j}\mid\widetilde U_{\boldsymbol j})
			\leq C\mathcal E_h.
			\label{eq:euler-temperature-remainder-bound}
		\end{align}
		Due to the  uniform boundedness of 
		$\widetilde\vartheta_{\boldsymbol j}$ and $\bA_{\boldsymbol j}$, we can estimate the projection residual.
		Consequently, by discrete Cauchy--Schwarz and the Young inequality,
		\begin{align*}
			|\mathcal R_{\mathrm{proj}}|
			\leq Ch^d\sum_{\boldsymbol j}
			|\be_{\boldsymbol j}||R_{\boldsymbol j}|
			\leq C h^d\sum_{\boldsymbol j}|\be_{\boldsymbol j}|^2
			+C h^d\sum_{\boldsymbol j}|R_{\boldsymbol j}|^2
			\leq C\mathcal E_h+Ch^2.
		\end{align*}
		Thus
		\begin{equation}\label{eq:euler-projection-remainder-bound}
			|\mathcal R_{\mathrm{proj}}|
			\leq C\mathcal E_h+Ch^2.
		\end{equation}
		Combining \eqref{eq:euler-relative-energy-decomposition},
		\eqref{eq:euler-weighted-interface-final},
		\eqref{eq:euler-temperature-remainder-bound}, and
		\eqref{eq:euler-projection-remainder-bound} and summing over directions proves
		\eqref{eq:euler-relative-energy-evolution}.
	\end{proof}
	
	\section*{Generative AI use}
	The authors used ChatGPT to edit the English language and assist with \LaTeX{} formatting.
	They reviewed all changes and take full responsibility for the final manuscript.
	
	\section*{Data availability statement}
	Data/code are available on request from the corresponding authors.

	\enlargethispage{2\baselineskip} % Keep the author addresses together.
\end{document}